\documentclass[11pt,reqno]{amsart}
\usepackage[T1]{fontenc}
\usepackage{lmodern,amsmath,amssymb,mathtools,microtype,enumitem}
\usepackage[a4paper,textwidth=6.20in,textheight=9.20in,centering]{geometry}
\usepackage{xcolor,booktabs}
\definecolor{deepblue}{HTML}{174666}
\usepackage[unicode,colorlinks=true,linkcolor=deepblue,citecolor=deepblue,urlcolor=deepblue,bookmarksnumbered]{hyperref}

\setlist[enumerate]{leftmargin=*,itemsep=.25em,topsep=.35em}
\newtheorem{theorem}{Theorem}[section]
\newtheorem{lemma}[theorem]{Lemma}
\newtheorem{proposition}[theorem]{Proposition}
\newtheorem{corollary}[theorem]{Corollary}
\theoremstyle{definition}
\newtheorem{definition}[theorem]{Definition}
\newtheorem{example}[theorem]{Example}

\newcommand{\C}{\mathbb C}
\newcommand{\PP}{\mathbb P}
\newcommand{\R}{\mathbb R}
\newcommand{\Z}{\mathbb Z}
\newcommand{\Cs}{\C^*}
\newcommand{\ddc}{\mathrm i\partial\bar\partial}
\newcommand{\vol}{\mathrm dV}
\newcommand{\id}{\mathrm{id}}

\DeclareMathOperator{\Ric}{Ric}
\DeclareMathOperator{\Bl}{Bl}
\DeclareMathOperator{\Div}{div}

\DeclareMathOperator{\tr}{tr}

\DeclareMathOperator{\ord}{ord}
\DeclareMathOperator{\Rea}{Re}
\DeclareMathOperator{\Ima}{Im}
\allowdisplaybreaks
\numberwithin{equation}{section}
\newcommand{\Q}{\mathbb Q}
\newcommand{\OO}{\mathcal O}
\DeclareMathOperator{\Spec}{Spec}
\DeclareMathOperator{\Proj}{Proj}
\DeclareMathOperator{\PGL}{PGL}

\newcommand{\dd}{\mathrm d}
\newcommand{\dc}{\dd^c}
\newcommand{\ii}{\mathrm i}
\newcommand{\om}{\omega}

\DeclareMathOperator{\Scal}{Scal}

\hypersetup{pdftitle={Orbifold Kahler-Ricci shrinker surfaces with a quotient end},
pdfauthor={Zhenjian Wang},
pdfsubject={Classification, asymptotic cones and examples}}
\begin{document}
\title[Orbifold shrinkers with a quotient end]{Orbifold K\"ahler--Ricci shrinker surfaces\\ with a quotient end}
\author[Zhenjian Wang]{Zhenjian Wang}
\address{Hefei National Laboratory, Hefei 230088, China}
\email{wzhj@ustc.edu.cn}
\date{}
\begin{abstract}
We classify complete gradient K\"ahler--Ricci shrinkers on complex
surfaces with at most isolated orbifold singularities and an end
biholomorphic to that of $\C^2/\Gamma$, where $\Gamma\subset U(2)$
is finite and acts freely on $S^3$. For the plane end we obtain non-toric shrinkers and explicit toric metrics on weighted
blowups, showing the complexity of classification of orbifold shrinkers compared with the smooth case.
\end{abstract}
\maketitle
\tableofcontents

\section{Introduction}\label{sec:intro}
For smooth complete K\"ahler--Ricci shrinker surfaces, a complex
quotient end leaves only two possibilities. They are the Gaussian
plane and the ordinary blowup of the plane with the
Feldman--Ilmanen--Knopf metric~\cite{FIK}. Both are toric and both
have the plane as their completed complex cone. This is the conical
case of the smooth classification, completed by the curvature
estimate of Li and Wang~\cite[Theorem 1.2]{LW}. Under the end
hypothesis considered here we prove scalar curvature decay directly,
so the smooth conclusion also follows from
Conlon--Deruelle--Sun~\cite[Theorem E(3)]{CDS}.

Allowing isolated quotient singularities changes the classification
even when the end is biholomorphic to the complement of a ball in
$\C^2$. There are then non-toric examples, families of pairwise
nonbiholomorphic surfaces, and modifications on which the
anticanonical divisor is relatively ample but no shrinker exists.
Our main result, Theorem~\ref{th:main}, distinguishes these cases
by a numerical criterion on a marked projective line.

Throughout the paper, $X$ is a connected, effective, complete
K\"ahler orbifold of complex dimension two with at most isolated
orbifold singularities. We use the canonical orbifold structure
on its underlying normal surface. Each local group acts freely on
the unit sphere in a uniformizing chart centered at a singular
point. We normalize the shrinker potential $f$ by
\begin{equation}\label{eq:sol}
 \Ric_g+\nabla^2 f=g,\qquad R_g+|\nabla f|^2=2f .
\end{equation}
Here $R_g$ is the real scalar curvature. The second identity fixes
the additive constant. The first implies that $V=\nabla f$ is real
holomorphic and $JV$ is Killing.

\begin{definition}
A \emph{complex quotient end} is a biholomorphism, taking infinity to
infinity in both directions, between complements of compact sets in $X$ and in
$Y=\C^2/\Gamma$, where $\Gamma\subset U(2)$ is finite and acts
freely on $S^3$. We allow the trivial group. A \emph{plane end}
means $\Gamma=1$.
A shrinker is \emph{toric} if it admits an effective two-torus of
holomorphic isometries.
\end{definition}

We ask which consequences of the smooth classification survive for
orbifolds. More precisely, consider the following questions.
\begin{enumerate}[label=\textup{(\alph*)},leftmargin=2.4em]
\item Must every shrinker with a complex quotient end be toric?
\item Does a plane end force $X$ to be smooth?
\item Does a plane end force the shrinker to be toric?
\item Does a plane end together with toricity force $X$ to be smooth?
\end{enumerate}

\begin{theorem}[Two plane-end constructions]\label{th:examples}
Singular shrinkers with a plane end occur in torus ranks one and two.
\begin{enumerate}[label=\textup{(\roman*)}]
\item Blow up the origin of $\C^2$, blow up three distinct points
of the exceptional line, and contract the strict transform of that
line. The resulting surface $X_*$ has one singularity of type
$\frac14(1,1)$ and admits a complete shrinker. It admits no effective
holomorphic action of a compact two-torus.
\item For every $n\ge2$, the weighted blowup
$X_n=\Bl_{(x^n,y)}\C^2$ has one singularity of type $A_{n-1}$
and carries a complete toric shrinker given by
\eqref{metric} and \eqref{eq:norm-ortho}.
\end{enumerate}
Each metric is unique up to biholomorphism. Both constructions have a
nonflat K\"ahler cone at infinity with link diffeomorphic to $S^3$
and normal analytic completion $\C^2$.
\end{theorem}

In particular, even a plane end forces neither smoothness nor
toricity, and imposing toricity still allows singularities.
The distinction between the complex structure and the metric at
infinity is essential. A flat metric cone at infinity would exclude
both constructions by the following theorem.

\begin{theorem}[Geometry at infinity]\label{th:ac}
A shrinker with a complex quotient end admits a proper holomorphic
map $\pi:X\to Y$, an isomorphism off the fiber over $o=[0]$.
In suitable linearizing coordinates on the cover, put
\[
 \delta_L(z_1,z_2)=(L^{b_1}z_1,L^{b_2}z_2),\qquad b_i>0 .
\]
One can choose the $b_i$ so that $\delta_L$ is the flow of $V$
at time $\log L$ and commutes with $\Gamma$. There is a
$\Gamma$-invariant K\"ahler cone metric $g_C$ on $\C^2\setminus\{0\}$
with dilations $\delta_L$ such that, writing $g$ also for the lifted
metric, for every compact annulus $K$ and $k\ge0$,
\begin{equation}\label{eq:ac}
 \|L^{-2}\delta_L^*g-g_C\|_{C^k(K)}\le C_{K,k}L^{-2}
 \qquad (L\gg1).
\end{equation}
The quotient cone has link diffeomorphic to $S^3/\Gamma$ and normal
analytic completion $Y$. Its scalar curvature is strictly positive
off the vertex if $\pi$ contracts a curve. Otherwise the shrinker is
a Gaussian quotient.
\end{theorem}

For smooth shrinkers, Li and J.~Zhang~\cite[Theorems 1.3 and 1.4]{LJZ}
establish conical convergence on the isomorphism locus of the
associated Fano fibration and characterize conical asymptotics.
Their subsequent work~\cite{LJZcone} gives a dimension-dependent
scalar curvature bound and uniqueness of the tangent cone at
infinity. Conlon and Deruelle~\cite{CD} prove asymptotic conicality
and uniqueness on resolutions of K\"ahler cones. Here the exceptional
fiber can contain orbifold points. The key estimate in
Lemma~\ref{lem:eigen} controls differentials of homogeneous functions
on the finite cover of the end. It requires no smooth global cover
of $X$. In fact, neither family in Theorem~\ref{th:examples} admits
such a cover, as we show in Corollary~\ref{cor:cover}.

\subsection{The classification problem}
The contraction in Theorem~\ref{th:ac} reduces the problem to
modifications of a fixed affine surface. For a toric modification,
positivity of the anticanonical degree on each exceptional curve
suffices for existence. A non-toric modification has an effective
circle action whose complexification has rational quotient
$\PP^1$. The invariant divisors over a marked point $P$ determine
a piecewise affine function $u_P$. Averaging $u_P$ against the
reduced soliton measure gives a weight $\alpha_P$. The condition
for existence is
\[
                   2\max_P\alpha_P<\sum_P\alpha_P .
\]
The weights depend on the discrete data. The positions of the
marks enter the biholomorphism classification.

For example, take $k\ge3$ distinct directions, give them positive
integer heights $h_i$, and let $F$ be the product of their defining
linear forms raised to these powers. Write $H=\sum h_i$ and
$\mathfrak m=(x,y)$. We obtain
\begin{equation}\label{eq:preview}
 \Bl_{(F,\mathfrak m^{H+1})}\C^2\ \text{admits a shrinker}
 \quad\Longleftrightarrow\quad 2\max_i h_i<H .
\end{equation}
Thus the heights $(1,1,1)$ give $X_*$, whereas $(2,1,1)$ lie on
the excluded boundary. With four or more directions their positions
give moduli even though the inequality is independent of position.

\subsection{Relation to previous work}
Sun and J.~Zhang~\cite[Theorem 1.1]{SZ} associate polarized Fano
fibrations to smooth shrinkers. Hallgren and J.~Zhang~\cite[Theorem A]{HZ}
do so for singular shrinkers arising as noncollapsed limits of
K\"ahler--Ricci flows. Here the complex end determines the contraction
and its base without any assumption that $X$ arises as a flow limit.

The algebraic description uses graded surface rings and invariant
divisors as in Flenner--Zaidenberg~\cite{FZ} and
Petersen--S\"u{\ss}~\cite{PS}. In the compact setting Ilten
and S\"u{\ss}~\cite{IS} give an equivariant stability criterion for
Fano manifolds of complexity one. Here we prove the rank-one
criterion directly on the noncompact surface. Concentrating the
reduced areas near a mark gives necessity. Rigidity of the initial
variation excludes equality. Conversely the strict inequality gives
an interval of admissible H\"older exponents in Onofri's inequality.
This yields estimates on compact cyclic quotients that persist
as the added divisor recedes to infinity.

For smooth noncompact shrinkers, Esparza and J.~Zhang~\cite{EZ}
prove a Matsushima theorem, uniqueness up to biholomorphism and
K-polystability. Cifarelli, Conlon and Deruelle~\cite{CCD} deduce
existence on resolutions of K\"ahler cones from properness of the
Ding functional under a polar decomposition hypothesis.

For toric orbifolds, Li and W.~Zhang~\cite{LZ} study uniqueness.
The real Monge--Amp\`ere theorem of Collins, Huang, Tong and Xu
\cite[Assumption 1.1 and Theorem 2.16]{CHTX} applies to the
unbounded polygons with primitive normals occurring here.
Following their compact approximation strategy~\cite[Section 3]{CHTX},
we give a proof in fixed orbifold charts using the compact theorem
of Legendre~\cite{Legendre}. See also Shi and Zhu~\cite{ShiZhu}
for compact toric Fano orbifolds and Wang and Zhu~\cite{WZ} for
an exhaustion construction on noncompact toric manifolds.
For the single-ray examples we solve the orthotoric equations
explicitly in the coordinates of Legendre and
T{\o}nnesen-Friedman~\cite{LT}.

\subsection*{Acknowledgements}
The author is supported by grant NSFC-12301100.

\subsection*{AI disclosure}
The results and arguments presented in this paper were developed
with substantial assistance from ChatGPT 6.3 Astra Pro. To study the geometry and topology of algebraic surfaces, the author used the K\"ahler–Ricci flow as a primary tool, expecting that the flow limits would simplify the original surface. Since these limits are usually orbifold K\"ahler–Ricci shrinker surfaces, classifying them is essential.
The author used ChatGPT to investigate orbifold K\"ahler–Ricci shrinker surfaces with a quotient end, in order to show how complex the flow limits might be.

\section{Classification and numerical conditions}\label{sec:statement}
We identify triples by biholomorphic isometries respecting the
normalized potential. The chosen end coordinates are forgotten.
We compute intersection numbers on the underlying normal surfaces.
Since all local groups act freely away from the chart centers, the
orbifold canonical class agrees with the rational canonical class
of the underlying surface.

\begin{theorem}[Classification]\label{th:main}
For a fixed complex quotient end, the following data parametrize the
normalized shrinkers up to biholomorphic isometry. The same
equivalence tests classify their underlying complex surfaces.
Each admissible surface carries one normalized shrinker up to
biholomorphism.
\begin{enumerate}[label=\textup{\textbf{\Alph*.}}]
\item \textbf{The unmodified quotient.} Take $X=Y$.
Equip it with the flat Gaussian metric and $f=|z|^2/2$.
For varying end groups two such surfaces are equivalent exactly
when the two representations are linearly conjugate.

\item \textbf{Modified toric surfaces.}
This case requires a cyclic group, which we diagonalize. In the cocharacter
lattice $N$ of $(\Cs)^2/\Gamma$ take the primitive boundary rays
$v_0,v_{s+1}$ of the first quadrant and a nonempty ordered list
of primitive interior rays $v_1,\ldots,v_s$. Use all successive
two-dimensional cones. In the positive orientation write
$[u,v]=\det_N(u,v)$. For $1\le i\le s$ require
\begin{equation}\label{eq:tor}
 [v_{i-1},v_{i+1}]<[v_{i-1},v_i]+[v_i,v_{i+1}].
\end{equation}
Equivalently all the displayed normals must define facets of
\begin{equation}\label{eq:poly}
 \mathcal P=\{y\in N_\R^*:\langle y,v_i\rangle\ge -1,\quad
                         0\le i\le s+1\}.
\end{equation}
The holomorphic part of the gradient is
$\sum \xi_j z_j\partial_{z_j}$ on the open torus, where $\xi$
is determined by $\int_{\mathcal P} y e^{-\langle\xi,y\rangle}\,dy=0$.
Two lists give the same surface exactly when a lattice isomorphism
identifies the fans. In particular, reversal is allowed when realized
by such an isomorphism. For $\Gamma=\frac1n(1,q)$ one uses
$N=\Z^2+\Z(1,q)/n$ with $\gcd(n,q)=1$.

\item \textbf{Modified non-toric surfaces.}
Take an integer $b$, a set $S$ of at least three distinct points
of $B=\PP^1$, and at each $P\in S$ a strictly increasing rational list
\begin{equation}\label{eq:data}
  0\le d_{P0}<1,\quad d_{P0}<\cdots<d_{P r_P},\quad
  d_{Pi}=\ell_{Pi}/k_{Pi},\quad k_{Pi}>0,\quad
  \gcd(\ell_{Pi},k_{Pi})=1 .
\end{equation}
A one-entry list is allowed only if $k_{P0}>1$.
Require $\sum r_P>0$. Choose an auxiliary $Q\notin S$ and put
\[
 D_0=bQ+\sum_{P\in S}d_{P0}P,\qquad
 D_+=bQ+\sum_{P\in S}d_{P r_P}P .
\]
For a rational divisor $D$ put
\[
 \chi(D)=2-\sum_P(1-1/k_P),\qquad
 Y(D)=\Spec\bigoplus_{j\ge0}
 H^0(B,\OO_B(\lfloor jD\rfloor))w^j,
\]
where $k_P$ is the reduced denominator of its coefficient, one
at every point outside its support.
Require
\begin{equation}\label{eq:chi}
 \deg D_0>0,\quad \chi(D_0)>0,\quad Y(D_0)\simeq Y,\quad
 \chi(D_+)>0,\qquad a=-\frac{\chi(D_+)}{\deg D_+}.
\end{equation}
The group test can equivalently be made on the quotient germ
at the vertex of $Y(D_0)$. For each nonempty chain define $t_{Pi}$ as follows and impose the
indicated strict inequalities.
\begin{equation}\label{eq:t}
 t_{Pi}=\frac{k_{Pi}-k_{P,i-1}}
 {k_{P,i-1}\ell_{Pi}-k_{Pi}\ell_{P,i-1}}\quad(1\le i\le r_P),
 \qquad t_{P1}>\cdots>t_{P r_P}>a .
\end{equation}
There is one further condition. Put
\begin{equation}\label{eq:A}
 u_P(t)=\max_{0\le i\le r_P}\left(1-\frac1{k_{Pi}}-d_{Pi}t\right),
 \qquad A(t)=2+bt-\sum_{P\in S}u_P(t).
\end{equation}
For the unique $c>0$ making $\int t\,d\sigma(t)=0$, set
\begin{equation}\label{eq:measure}
 d\sigma(t)=\frac{A(t)e^{-ct}\,dt}{\int_a^\infty A(s)e^{-cs}\,ds}
 \quad (a<t<\infty),\qquad
 \alpha_P=\int u_P\,d\sigma .
\end{equation}
Retain precisely the lists satisfying
\begin{equation}\label{eq:test}
                   2\max_{P\in S}\alpha_P<\sum_{P\in S}\alpha_P.
\end{equation}
The vector field $\nabla f$ is $c$ times the generator of the
positive real action on the graded cone, lifted to the model.
The surface is constructed in Section~\ref{sec:construction}.
Two such surfaces are biholomorphic exactly when the integers
$b$ agree and an element of $\PGL_2(\C)$ carries the marked
points to one another preserving their entire lists. The auxiliary
$Q$ has no significance.
\end{enumerate}
\end{theorem}

In particular, at fixed discrete data in C, the parameter space is
the configuration of $|S|$ ordered distinct points on $\PP^1$
modulo $\PGL_2$, further divided by permutations of equal lists.
It has dimension $|S|-3$. The two Euler characteristic tests in \eqref{eq:chi}
use only the denominators. At most three denominators can exceed
one at either end. If there are three, in increasing order they are
$(2,2,n)$, $(2,3,3)$, $(2,3,4)$ or $(2,3,5)$.

In C, start with the partial resolution of $Y(D_0)$ given by its
grading. Over each marked point insert the rays $(k_{Pi},\ell_{Pi})$
for $i>0$ and then contract the strict transform of the zero
section. This specifies the whole surface. The unused point
$Q$ contributes the linear term $-bt$ to the list of local
functions, so it contributes zero to their weighted means.
Proposition~\ref{prop:table} simplifies the test. For instance,
when all denominators are one, every list is $(0,h_P)$ and the
only extra condition is $2\max h_P<\sum h_P$.

\begin{corollary}\label{cor:smooth}
If $X$ is smooth, then $\Gamma=1$. The solutions are the Gaussian on
$\C^2$ and the Feldman--Ilmanen--Knopf soliton on $\Bl_0\C^2$.
Even with this same end, the orbifold list contains infinitely many
toric surfaces and non-toric surfaces with continuous moduli.
\end{corollary}

\subsection{Organization of the argument}
We call a \emph{candidate} a projective modification $\pi:X\to Y$,
an isomorphism away from $o=[0]$, with isolated quotient
singularities, a lifting of a contracting algebraic $\Cs$-action on
$Y$, and
\begin{equation}\label{eq:fano}
              -K_X\cdot C>0
       \quad\text{for every irreducible exceptional curve }C .
\end{equation}
This is relative ampleness, by the dimension of the fibers.

Sections~\ref{sec:contraction} and \ref{sec:cone} recover the
contraction and prove Theorem~\ref{th:ac}. Sections~\ref{sec:construction}
and \ref{sec:equivalence} classify candidates before imposing
\eqref{eq:test}. A finite jet argument makes the comparison
independent of the chosen action. Section~\ref{sec:jets} identifies
the isometry rank and treats classes A and B, with the toric
existence proof in Section~\ref{sec:toric}.
Sections~\ref{sec:speed}--\ref{sec:limit} prove the rank-one
criterion. Section~\ref{sec:tests} simplifies it. We prove
Theorem~\ref{th:examples} in Sections~\ref{sec:three}
and~\ref{sec:weighted}.

\section{The canonical contraction and its linearization}\label{sec:contraction}
\subsection{Extending the end}
We first recover the affine base without assuming the existence
of a global holomorphic map on the compact core.

\begin{lemma}\label{le:contraction}
The end coordinates extend to a proper bimeromorphic map $\pi:X\to Y$
with connected fibers, an isomorphism away from finitely many fibers.
Every holomorphic function on $X$ descends to $Y$.
\end{lemma}
\begin{proof}
Glue in the line at infinity of $\PP^2/\Gamma$ using the given
identification, resolving the resulting compact normal surface to
a smooth compact complex surface $S$. Shrinking the end first gives
a collar on both sides of the gluing. Let $D$ be the pullback of
the image of the line at infinity. It is an effective rational divisor
with $D^2>0$, by finite pullback and the projection formula. Its
support is connected and consists of rational curves. These facts are
local to a neighborhood of infinity, where the compactification agrees
with the projective quotient.

A positive integral multiple of $D$ is big by surface
Riemann--Roch. Indeed $K_S-mD$ has negative degree against a
Gauduchon metric for large divisible $m$, so its space of sections
vanishes. Thus $S$ is Moishezon and hence projective by the
projectivity theorem for smooth Moishezon surfaces. The Albanese
map contracts the support of $D$. The pullback of an ample class
on the Albanese variety is nef and perpendicular to $D$, so the
Hodge index theorem forces it to be numerically zero. The map is
constant, and $H^1(S,\mathcal O_S)=0$.

An invariant polynomial on $\C^2$ gives a meromorphic function near
infinity with poles bounded by $mD$. Its principal part extends to
a section of $\mathcal O_S(mD)$ by the exact sequence with kernel
$\mathcal O_S$. The difference near infinity is holomorphic across
the divisor and descends by normality. On lifting to $\PP^2$ it is
constant by Hartogs extension on the affine chart and compactness.
Adjusting this constant gives the original polynomial on the end.
The extension descends on the core by normality as well. Apply this
argument to generators of $\C[x,y]^\Gamma$. Their relations persist
by the identity theorem, giving $\pi$. It is proper because it is
the given end identification there. Normality and Stein factorization
give $\pi_*\mathcal O_X=\mathcal O_Y$ and connected fibers. The
exceptional set of a surface modification inside a compact set
has only finitely many components. The normal compactification itself is
Moishezon with only rational singularities, hence projective by
Artin's theorem on normal Moishezon surfaces with rational
singularities (see~\cite[Introduction]{Fujiki}). The
map extends over the line at infinity with target $\PP^2/\Gamma$,
so GAGA gives projectivity over $Y$.
\end{proof}

\subsection{The attracting field}
Write $V=\nabla f$, $W=V^{1,0}$ and $\Delta_f=\Delta-\langle V,\nabla\cdot\rangle$.
By scalar nonnegativity for complete shrinking orbifold solitons
\cite[Theorem 1.2]{Deng} (with potential $-f$ and parameter $-2$ in that convention) and the orbifold growth estimates of Li and W.~Zhang
\cite[Propositions 3.9--3.10]{LZ} applied to $(X,2g,f)$, we have
\begin{equation}\label{eq:basic}
 R_g\ge0,\quad |\nabla f|^2\le 2f,\quad \Delta_f f=4-2f,\quad
 C^{-1}d(p,\cdot)^2-C\le f\le C(1+d(p,\cdot)^2).
\end{equation}
In particular $V,JV$ are complete. The closure of the flow of
$JV$ is a compact torus, since it is isometric and preserves the
compact minimum set of $f$. The isometries preserving $f$ form
a compact Lie group by properness of the isometry action. Both
flows descend through $\pi$ by Lemma~\ref{le:contraction}.

\begin{lemma}\label{le:linear}
After a biholomorphic change of coordinates on the quotient, the
lift of $W$ to $\C^2$ is
\[
                  W=b_1 z_1\partial_{z_1}+b_2 z_2\partial_{z_2},
                       \qquad b_i>0 ,
\]
and commutes with $\Gamma$. All exceptional curves are over $o$.
\end{lemma}
\begin{proof}
Lift the field on the exterior through the quotient and extend its
coefficients by Hartogs. Equivariance and the relation to the
downstairs field persist by the identity theorem. Both real flows
are complete upstairs, since the quotient map is finite and proper.
The imaginary flow has compact closure upstairs by normal families
applied also to the inverse maps. Call this torus $T$.

The negative real trajectories stay in compact sets by
\eqref{eq:basic}, first on $X$ and then on both bases. Their
accumulation points on $X$ are critical, since $f$ decreases and
is constant on each limit set. The critical set is the fixed locus
of a compact torus on $X$. Its at most countably many connected
components are compact, since $f$ is constant on each. Each maps
to a point in the affine base. Thus upstairs the joint set of
possible backward limits is at most countable.

For an entire $T$-eigenfunction $h$, write
$h(\exp(-sV)z)=e^{-s\alpha}h(z)$. Boundedness on each backward
trajectory forces $\alpha\ge0$ if $h\ne0$. At weight zero its
image is at most countable, hence it is constant. The Fourier
components of the two coordinate functions separate points by
Fourier uniqueness. Consequently all trajectories converge to the
same point. It is fixed by $\Gamma$, and we take it as the origin.
The finite exceptional image is invariant, hence lies there.
Linearize the compact group generated by $T$ and $\Gamma$ at the
origin by holomorphic averaging. There are no nonpositive linear weights. Indeed, a
trajectory converging to the origin eventually remains in the
linearizing chart. Every coordinate of nonpositive weight must then
vanish on that trajectory. A countable union of forward integer
translates of a proper coordinate subspace cannot contain an open
set. Extending this chart by negative flow followed by
inverse linear flow gives a global biholomorphism. Injectivity follows
by flowing into the chart, and surjectivity follows from linear
contraction. Diagonalize with respect to a Hermitian form averaged
over the compact group generated by $T$ and $\Gamma$.
\end{proof}

Write $\omega$ for the K\"ahler form, with $\omega=\mathrm i
g_{i\bar j}dz^i\wedge d\bar z^j$. On the exceptional curves, integration of $\rho+\ddc f=\omega$
gives $-K_X\cdot C=\int_C\omega/(2\pi)>0$. Here $\rho$ is the Ricci
form. The intersection is computed
on the normalization of the curve using finite charts and the
rational first Chern class. 

\subsection{The intrinsic ideal}
The linearized model is algebraic even if the change of end
coordinates was transcendental. Indeed, put $E=K_X-\pi^*K_Y$.
By negative definiteness of the exceptional intersection matrix
and \eqref{eq:fano}, its coefficients are strictly positive when
there are exceptional curves. Equivalently apply the negativity
lemma to $-E$. If any coefficient vanished, we would have $E\cdot C\ge0$.
For sufficiently divisible $r$,
\begin{equation}\label{eq:ideal}
 I_r=\pi_*\mathcal O_X(-rE)\ \subset\ \mathcal O_Y,\qquad
                      X=\Bl_{I_r}Y .
\end{equation}
Indeed $-E$ is relatively ample, and a sufficiently divisible
Veronese of its relative section algebra is generated in degree
one. The ideal has finite colength, so is determined by a finite
jet and is polynomial in any new coordinates. It is intrinsic to
the contraction. The torus preserves the ideal, hence so does its
complexification. A positive integral direction exists in the
torus by density of rational directions. Indeed the strictly
positive weight conditions cut out an open cone containing the
original real direction. Taking a positive integral multiple
of a rational point in that cone suffices. Hence $I_r$ is homogeneous
for a positive grading.

\section{From a complex quotient end to a metric cone}\label{sec:cone}

We prove Theorem~\ref{th:ac} in the coordinates of
Lemma~\ref{le:linear}. Pull $g,f$ back from the complement of the
exceptional fiber to $\C^2\setminus\{0\}$. As in the proof of
\cite[Theorem 1.3]{LJZ}, a lower bound for the rescaled metrics
will give smooth convergence by volume evolution and interior
estimates. Here we obtain that bound directly from the gradients
of monomials on the cover. The next estimate uses only the exterior
of a fixed level set, so completeness at the missing origin of the
cover plays no role.

\begin{lemma}\label{lem:eigen}
Let $u$ be the real or imaginary part of a holomorphic function
on the lifted end and suppose $Vu=\lambda u$, $\lambda>1$.
Then, outside a larger compact set,
\[
                         |du|_g^2\le C f^{\lambda-1}.
\]
\end{lemma}
\begin{proof}
Write $d\mu=e^{-f}\vol_g$. As $u$ is harmonic,
$\Delta_f u=-\lambda u$. Choose $B_0$ above the values of $f$
on the compact core, including all critical points. Integrating
$\Div(e^{-f}u^2\nabla f)$ on $B_0<f<B$ gives
\[
 \int_{\{B_0<f<B\}}(2\lambda+4-2f)u^2\,d\mu\ge -C_{B_0}.
\]
The outer flux is nonnegative, and the inner flux is fixed.
The positive part of the integrand has compact support in the
closed end. Exhaustion gives $u\in L^2(d\mu)$ there. Testing the
eigenfunction equation against $\chi^2u$ also gives $du\in L^2$
on a smaller end. Indeed the integral of $\chi^2|du|^2$ is bounded
by $2\lambda\int\chi^2u^2+4\int u^2|d\chi|^2$ in the weighted measure.
One takes a fixed inner cutoff times
$\chi_0(\sqrt{1+f}/j)$, using \eqref{eq:basic}.

Put $v=|du|_g$. The real Bochner formula gives
$\frac12\Delta_f v^2=|\nabla^2u|^2+(1-\lambda)v^2$.
By Kato's inequality $(\Delta_f+\lambda-1)v\ge0$ on $\{v>0\}$.
For $p=(\lambda-1)/2$ and $b=(f-A)^p$ we have, on $f>2A$,
\[
 (\Delta_f+\lambda-1)b
 =p(f-A)^{p-1}\left(4-2A+(p-1)\frac{|\nabla f|^2}{f-A}\right)\le0
\]
once $A$ is large. Thus $w=v/b$ satisfies
$\Div(b^2 e^{-f}\nabla w)\ge0$ wherever $w>0$. Choose $M>0$
strictly larger than the values on $f=2A$. Testing with
$\chi^2(w-M)_+$ for the outer cutoffs yields
\[
 \int \chi^2|\nabla(w-M)_+|^2 b^2\,d\mu
 \le 4\int |d\chi|^2 v^2\,d\mu\longrightarrow0 .
\]
Since the positive part vanishes on a collar of the inner level,
it vanishes throughout the end.
\end{proof}

\begin{proof}[Proof of Theorem~\ref{th:ac}]
The crucial point for unequal, possibly incommensurable speeds
is to choose $m$ with $m\min b_i>1$. Use all degree-$m$ monomials
$z_1^jz_2^{m-j}$, whose real and imaginary parts have weights
$\lambda_j=jb_1+(m-j)b_2$. Their differentials span the real
cotangent space away from the origin. For instance where $z_1\ne0$
one can use $z_1^m$ and $z_1^{m-1}z_2$. They need not descend
through $\Gamma$.

Set $\Phi_\tau=\delta_{\tau^{-1/2}}$, $g_\tau=\tau\Phi_\tau^*g$,
and $F_\tau=\tau\Phi_\tau^* f$ for $0<\tau\le1$.
From \eqref{eq:sol} and $\partial_\tau\Phi_\tau=-V\circ\Phi_\tau/(2\tau)$,
\begin{equation}\label{eq:flow}
 \partial_\tau g_\tau=\Ric_{g_\tau},\qquad
 \partial_\tau F_\tau=\tfrac12\Phi_\tau^*R_g\ge0,\qquad
 \partial_\tau\log\vol_{g_\tau}=\tfrac12 R_{g_\tau}\ge0 .
\end{equation}
On any fixed compact annulus, for a monomial component $u$ as above
and small $\tau$, homogeneity and Lemma~\ref{lem:eigen} give
\[
 |du|^2_{g_\tau}
 =\tau^{\lambda_j-1}|du|_g^2\circ\Phi_\tau
 \le C F_\tau^{\lambda_j-1}\le C f^{\lambda_j-1}.
\]
Their spanning property on the compact annulus bounds $g_\tau$
below by a fixed positive multiple of the Euclidean metric.
The upper determinant bound from \eqref{eq:flow} then bounds
$g_\tau$ above. With time $-\tau$ this is K\"ahler--Ricci flow.
The interior estimates of Sherman--Weinkove~\cite[Corollary 1.2]{SW},
applied on slightly larger annuli starting at a fixed negative time,
give all spatial derivative bounds. Equation~\eqref{eq:flow}
bounds the time derivative in every such norm. Integration gives
a positive smooth limit $g_C$ with error $O_k(\tau)$, proving
\eqref{eq:ac} without a subsequence.

The field $V$ is the gradient of $F_\tau$ for $g_\tau$ and
$\nabla^{g_\tau}V=\id-\tau\Ric_{g_\tau}^{\sharp}$.
Thus $\nabla^{g_C}V=\id$. Set $r_C=|V|_{g_C}$.
Then $\nabla r_C=V/r_C$, $\mathcal L_Vg_C=2g_C$ and
\begin{equation}\label{eq:ftau}
 2F_\tau=|V|_{g_\tau}^2+\tau^2R_{g_\tau}\longrightarrow r_C^2 .
\end{equation}
Each orbit meets both the Euclidean unit sphere and $\{r_C=1\}$
transversely and exactly once. This identifies the two links
$\Gamma$-equivariantly, and the flow gives
$g_C=dr_C^2+r_C^2g_{\{r_C=1\}}$. The completion adds one point.
The convergence took place in fixed complex coordinates. Hartogs
extension upstairs and passage to invariants identify the normal
analytic completion downstairs with $Y$.

The same limit holds in the pointed metric sense. In the gauge
$r_C$, the annulus $s\le r_C\le2s$ for $s\ge\sqrt\tau$ has
$g_\tau$-diameter at most $Cs$ by
$\delta_s^*g_\tau=s^2g_{\tau/s^2}$. Crossing it costs at least
$c_0s$ by the corresponding uniform lower bound. The remaining
core corresponds under $\Phi_\tau$ to a fixed compact neighborhood
of the exceptional fiber with distances scaled by $\sqrt\tau$.
Summing dyadic diameters bounds the diameter inside $r_C\le\epsilon$
by $C\epsilon$ when $\tau\le\epsilon^2$. Together with annular
convergence and the crossing bound this proves the assertion.

If $\pi$ is an isomorphism, the lifted metric extends to a complete
smooth shrinker on $\C^2$. By scalar decay and
\cite[Theorem E(3)]{CDS} it is Gaussian. Otherwise
$\Delta_f R_g=2R_g-2|\Ric_g|^2$ and the strong minimum principle
in charts imply $R_g>0$. Indeed $R_g\equiv0$ would force
$\Ric_g=0$, contradicting \eqref{eq:fano} by integration on an
exceptional curve. For completeness we give the scalar barrier
argument of Chow--Lu--Yang~\cite[Theorem 1]{CLY} in our normalization. Write
$R=R_g$ and $h=f^{-1}+3f^{-2}$. By \eqref{eq:basic},
\[
 (\Delta_f-2)h
 =-\frac{2R}{f^3}+\frac6{f^2}-\frac{24}{f^3}
      +\frac{18|\nabla f|^2}{f^4}
 \ \ge\ \frac2{f^2}-\frac{24}{f^3}>0
 \quad(f>12).
\]
Take $\epsilon>0$ with $R\ge\epsilon h$ on a sufficiently high
inner level. At infinity $\liminf(R-\epsilon h)\ge0$. A negative
minimum is impossible since $(\Delta_f-2)(R-\epsilon h)<0$.
Passing to the limit in $R_{g_\tau}\ge\epsilon/F_\tau$ yields
$R_{g_C}\ge2\epsilon/r_C^2$ and finishes the proof.
\end{proof}

\section{Construction from a marked projective line}\label{sec:construction}
\subsection{The partial resolution of a graded cone}
For $\deg D>0$ set
\[
 L(D)=\operatorname{Spec}_{B}\bigoplus_{j\ge0}
                  \OO_B(\lfloor jD\rfloor)w^j .
\]
Write $p:L(D)\to B$ for the projection and $C$ for its zero
section. This is the elliptic case of the
Dolgachev--Pinkham--Demazure description \cite{FZ}.
If the coefficient at $P$ is $\ell/k$ and $z$ is a local parameter
at $P$, the regular monomials $z^m w^j$ are precisely those with
$j\ge0$ and $km+\ell j\ge0$. In the terminology of \cite{PS}, the local fan consists of the
cone spanned by $(k,\ell)$ and $(0,1)$ in $\Z^2$. Denote its
vertical divisor by $F_P$. The chart is a cyclic quotient and
the order pair of $z,w$ on $F_P$ is $(k,\ell)$.

The affinization $L(D)\to Y(D)$ contracts $C$ to the vertex and
is an isomorphism elsewhere. Indeed pass to a Veronese with
$nD$ integral and very ample. The corresponding map for $nD$
is the usual contraction of the zero section of $\OO_B(-nD)$.
The maps to the Veronese models are finite by the decomposition
into $n$ residue classes and finite generation of the section
modules of the resulting coherent sheaves. This proves properness,
and localization by the nonvanishing sections of $nD$ proves the
assertion away from the vertex.

We have
\begin{equation}\label{eq:discr}
\begin{gathered}
 C^2=-\deg D,\qquad
 K_{L(D)}+C\sim_\Q p^*\left(K_B+\sum_P(1-1/k_P)P\right),\\
 K_{L(D)}=q^*K_{Y(D)}+
            \left(\frac{\chi(D)}{\deg D}-1\right)C ,
\end{gathered}
\end{equation}
where $q$ denotes the contraction and canonical divisors are
chosen compatibly. In fact $\operatorname{div}(w)=C+\sum\ell_P F_P$
and $p^*P=k_P F_P$. This yields $C\sim_\Q-p^*D$.
For a rational differential $\theta$ on $B$, the order of
$\theta\wedge dw/w$ along $F_P$ is $k_P\ord_P\theta+k_P-1$
and it has a simple pole along $C$. This proves the middle formula.
Since $\operatorname{Pic}(B)_\Q$ is generated by $D$, the indicated
difference $K_{L(D)}-(\chi(D)/\deg D-1)C$ is rationally trivial.
Pushforward proves that $K_{Y(D)}$ is $\Q$-Cartier and intersection
with $C$ gives the last equality. The pair $(L(D),C)$ is purely
log terminal by the cyclic charts. Consequently the vertex is
klt precisely when $\chi(D)>0$, equivalently a quotient point
in dimension two~\cite[Theorem 5.3]{CC}. The contracting action identifies
the entire cone with its linear quotient model. Indeed, lift the compact
circle to a local finite cover, linearize and extend the local
identification along contracting orbits. This explains the germ
test in \eqref{eq:chi}.

\subsection{Reading off the end group}
Here is a concrete version of the group test for any such $D$.
If there are at most two nonintegral coefficients, move all
integral degree to these points, adding auxiliary points if
needed, and write $D=(\ell_1/k_1)[0]+(\ell_2/k_2)[\infty]$.
The monomials $z^m w^j$ give the affine toric cone with rays
$(k_1,\ell_1)$ and $(-k_2,\ell_2)$ in $\Z^2$. Indeed its two
inequalities imply $j\ge0$ by positivity of $\deg D$.
The lattice spanned by the rays gives the smooth cover. The
kernel of its torus map to the torus of $\Z^2$, acting in the
two ray coordinates, is the required cyclic group.

For three nonintegral coefficients use the classical branched
cover $p':\PP^1\to B$ by the rotation group $G$ of the corresponding
spherical triple (dihedral, tetrahedral, octahedral or icosahedral).
The branch indices are the three denominators. Then $D'=(p')^*D$
is integral of degree $n=|G|\deg D$, and
\[
 Y(D')=\C^2/\mu_n,\qquad Y(D)=Y(D')/G .
\]
Indeed invariant sections descend to rational functions on $B$,
and their order inequalities are exactly those of $\lfloor jD\rfloor$.
Use the action on sections with $w$ fixed. All its lifts to
$\C^2$ form the desired group, with kernel $\mu_n$ over $G$.
The lifts are linear since they commute with scalar dilation by
connectedness, and extend across the origin. This group acts
freely away from the origin. At a point with stabilizer of order
$k$, the action on the nonzero fiber of $L(D')$ is faithful
because the local fiber coordinate is $w$ times a base parameter
to the power $-\ell$ with $\gcd(k,\ell)=1$. In either construction
one compares the resulting two-dimensional representation with
$\Gamma$ up to conjugacy.

\subsection{The two operations}
Begin with $L(D_0)$. Over $P\in S$ subdivide its local cone, in
order, by the rays
\[
 (k_{P0},\ell_{P0}),\ (k_{P1},\ell_{P1}),\ldots,
 (k_{P r_P},\ell_{P r_P}),\ (0,1).
\]
The first and last rays already existed. Use each successive
pair as a cone, leaving the surface unchanged over other points.
The modification is supported at the zero section, so these
local operations glue. Denote the result by $Z$ and the inserted
compact curves by $E_{Pi}$. The zero section still denoted by $C$
has a neighborhood isomorphic to $L(D_+)$, obtained using the last cone
at every marked point and the unchanged charts elsewhere.

Now replace that open $L(D_+)$ by $Y(D_+)$, gluing along the
complements of $C$ and the vertex. This contracts just $C$.
The result is $X$. The induced $Z\to X$ is proper as can be
checked on the two target opens. The preimage of the diagonal
of $X$ under the proper surjection $Z\times Z\to X\times X$ is
$\Delta_Z\cup(C\times C)$, hence $X$ is separated. The map to
$Y(D_0)$ descends by $D_+\ge D_0$ and is proper by proper
surjective descent. The only possible new singularity at the
center is the vertex of $Y(D_+)$. Every other chart is cyclic
or smooth. In particular \eqref{eq:chi} is exactly the required
quotient condition on the two cones.

\subsection{The intersection numbers}
Suppress $P$ and write $v_i=(k_i,\ell_i)$, $v_{r+1}=(0,1)$
and $\delta_i=[v_{i-1},v_i]$. The elementary toric intersection
formulas near $E_i$ give
\[
 E_i^2=-\frac{[v_{i-1},v_{i+1}]}{\delta_i\delta_{i+1}},\qquad
 E_{i-1}\cdot E_i=\frac1{\delta_i},\quad
 E_i\cdot E_{i+1}=\frac1{\delta_{i+1}},
\]
with $E_0=F_P$ (strict transform) and $E_{r+1}=C$.
They follow by intersecting the two coordinate characters'
principal divisors with $E_i$, using the local quotient orders at
the two ends. The local toric anticanonical divisor is the sum
of the boundary curves. Therefore on $Z$ one obtains
\[
 -K_Z\cdot E_i=\frac{t_i-t_{i+1}}{k_i},\qquad t_{r+1}=-1 .
\]
Here we used $k_i[v_{i-1},v_{i+1}]=
k_{i-1}\delta_{i+1}+k_{i+1}\delta_i$.
If $q:Z\to X$ contracts $C$, \eqref{eq:discr} replaces the
coefficient of $C$ in the local representative of $q^*(-K_X)$
by $\chi(D_+)/\deg D_+$. In particular
\begin{equation}\label{eq:intersections}
              -K_X\cdot E_{Pi}=\frac{t_{Pi}-t_{P,i+1}}{k_{Pi}},
                \qquad t_{P,r_P+1}=a .
\end{equation}
We use the same letter for a surviving curve downstairs.
This proves \eqref{eq:t} in both directions. A Cartier multiple
is relatively ample by the fiberwise criterion for a proper
morphism since every fiber has dimension at most one, and its degree
is positive on every curve component. If $C$ is retained, the final value is $-1$, and the additional
degree to test is $-K_Z\cdot C=\chi(D_+)-\deg D_+$. For an ordinary
fan in a single lattice the same intersection calculation gives
\[
 -K_X\cdot E_i
  =\frac{[v_{i-1},v_i]+[v_i,v_{i+1}]-[v_{i-1},v_{i+1}]}
 {[v_{i-1},v_i][v_i,v_{i+1}]} .
\]
This establishes \eqref{eq:tor} and explains why a fan subdivision
without the strict inequalities would overcount the possibilities.

\section{Exhaustion of the algebraic models and equivalence}\label{sec:equivalence}
\subsection{Why no other local modifications occur}
Take $I_m$ as in \eqref{eq:ideal}, with $m$ sufficiently divisible.
For a chosen effective positive action, $B=\Proj\C[Y]\simeq\PP^1$.
Indeed the effective action lifts up to isogeny and is weighted
diagonal on $\C^2$. The coarse base is a finite quotient of a
weighted projective line. Choose a rational function $w$ of
weight one by taking products and quotients of homogeneous
functions. For each $P$ the valuation of the closure of its
orbit on $Y$ has the form
\begin{equation}\label{eq:val}
  v_{P0}(g w^j)=k_{P0}\ord_P g+\ell_{P0}j,\qquad g\in\C(B)^* .
\end{equation}
The pair is primitive because the valuation filtration is homogeneous
by invariance, so the value on a sum of distinct weights is the
minimum of their values, and the value group of the field is $\Z$.
Here $k_{P0}>0$ is the order of a base parameter.
Regularity in codimension one now gives exactly the ring $Y(D_0)$
with coefficients $\ell_{P0}/k_{P0}$. The degree is positive
since the ring has dimension two. Changing $w$ to $h(z)w$
adds the principal divisor of $h$ to the coefficients. The quotient
description in \eqref{eq:discr} gives $\chi(D_0)>0$.

Normalize the main component of $X\times_Y L(D_0)$ and call it $Z$.
This is the normalized blowup of $I_m\OO_{L(D_0)}$, since the
blowup is obtained by taking the closure of the graph of generators
on the common dense open set. On a sufficiently small disk about
$P$ every homogeneous generator has the form
$\text{unit}\cdot z^a w^j$. Thus the normalized blowup is a toric
subdivision of the local cone. Indeed on a graph chart for one
generator one adjoins the monomial ratios to that generator and
normalization saturates this monoid. The dual cone is the region
on which the chosen exponent gives the least valuation. This
produces precisely the successive lists of rays above. Only
finitely many disks need nontrivial subdivisions.

The map $L(D_0)\to B\times Y$ is proper and quasi-finite, hence
finite. It is one-to-one on the zero section over $B$ and an
isomorphism onto its graph away from the vertex. It follows by
base change and normalization that $Z\to B\times X$ is finite
onto its image. A curve contracted by $Z\to X$ must therefore
dominate $B$. The only such curve over $o$ is $C$. Normality shows
that $Z\to X$ is either an isomorphism or exactly the contraction
of $C$ constructed above. Uniqueness of this contraction also
follows by taking the graph of two such contractions. Both
projections are proper birational with singleton fibers and normal
targets, hence isomorphisms.

\subsection{When is the action part of a two-torus?}
Call $P$ marked when $k_{P0}>1$ or $r_P>0$. Integral coefficients
at unmarked points can be moved to a single auxiliary point
by multiplying $w$ by a rational function. At marked points this
operation adds the same integer to every entry in a list. Normalize
the first entries to $[0,1)$ and put the remaining integral degree
$b$ at $Q$. This is possible since on $\PP^1$ every integral
divisor of degree zero is principal. Thus $b$ equals the sum of
the floors of the original outer coefficients and is intrinsic.

With at most two marked points, move them to $0,\infty$ and
put all integral degree there as well. Scaling the base coordinate
and scaling $w$ then give a two-torus on every chart and on the
contraction. Conversely, a second independent commuting torus
acts nontrivially on $B$ and preserves the marked points.
Indeed a torus acting trivially on the base acts by multiplication
on the generic one-dimensional torus orbit and has effective rank
at most one. The marked points are intrinsic by \eqref{eq:val}
and its counterparts for the exceptional valuations. Hence a
two-torus containing the chosen action forces at most two marks.

We explain why containment imposes no restriction, and why the
result classifies complex surfaces even after forgetting the
action. A biholomorphism descends by the Remmert property and lifts
on the base through the punctured universal covers, extending by
Hartogs with its inverse. The derivative intertwines the groups.
For $I_m$ as in \eqref{eq:ideal}, choose $k$ so large that
$\mathfrak m_{\C^2,0}^{k+1}\cap\C\{x,y\}^\Gamma\subset I_m$ in
the invariant local ring. Take the linear algebraic group of
invertible $k$-jets normalizing $\Gamma$ and preserving the
invariant jet subspace of $I_m$. Its derivative kernel is
unipotent and its identity component centralizes $\Gamma$.

A compact torus of automorphisms descends to the base fixing $o$,
the unique exceptional image. All lifts to its punctured universal
cover form a finite extension of the torus. The identity component
is a compact torus isogenous to the original one, and the lifts
extend across the origin. Their jets give a faithful representation
of this component, by holomorphic linearization of a compact group
at a fixed point.

Conversely, start with the given linear positive action and
extend its torus in the jet group to a maximal algebraic torus.
Let $T$ be the compact form of the latter and define the $k$-jet
\[
                   H=\int_T (D_0s)^{-1}s\,ds
\]
using probability Haar measure. Then $D_0H=\id$, and translation
in the integral gives $H\circ s=(D_0s)\circ H$ as $k$-jets
for every $s\in T$. The jet $H$ also commutes with $\Gamma$.
Let $\widehat H$ be its polynomial representative of degree at
most $k$. Since $\Gamma$ and the original positive subtorus act
linearly, $\widehat H$ commutes with them as a polynomial map.
The equivariance extends to the complexified subtorus, so
contraction extends local invertibility to global invertibility.
For the full torus $T$ we need only the identity of jets. It
implies that $D_0T$ preserves the jet of the transformed ideal,
hence the ideal itself by finite determinacy. The same holds for
its algebraic complexification, which therefore acts on the
transformed model.

Define the \emph{rank} of the modified model
as the maximum dimension of a compact torus of holomorphic
automorphisms. We have just shown it is the dimension of a
maximal torus of the jet group. It is one or two, since the
derivative kernel is unipotent. In rank two, $\Gamma$ centralizes a diagonal two-torus and so is
diagonal. Each coordinate character is faithful by freeness on
the sphere, so the group is cyclic.

For two models choose common $m,k$ and such linearized coordinates.
An isomorphism jet identifies their jet groups. Adjust it on the
target by conjugacy of maximal tori so that it identifies the
specified maximal tori. Its truncated Taylor polynomial now
intertwines the linear actions and the two finite groups exactly.
Its invertible derivative carries a positive direction to a
positive direction, so local invertibility extends globally by
contraction. It identifies the actual ideals and thus lifts.
In rank two this gives fan equivalence, since the dense torus orbit is unique and its choice of origin can be adjusted by a translation. In rank one it identifies
the effective primitive positive actions since reversal would change
attraction to repulsion. It therefore induces a projective linear
map on $B$ and changes $w$ by a rational multiple over that map.
The normalized lists and $b$ must agree. Conversely such an
identification of the data gives isomorphic charts and contractions.
This argument asserts the existence of an algebraic equivariant
isomorphism whenever there is a biholomorphism. Individual
biholomorphisms need not themselves be equivariant.

\subsection{The central curve in the non-toric case}
Put $\beta_{Pi}=1-1/k_{Pi}$ and use \eqref{eq:A}, even if we are
temporarily considering a model with $C$ retained.
If $C$ is retained set $a=-1$. Otherwise use \eqref{eq:chi}.
By \eqref{eq:intersections} and its retained version, successive
pieces at $P$ meet in the strict order \eqref{eq:t}. The last
entry is maximal near $a$, and the first near infinity.
Thus $A$ is concave and increasing, with all slopes at least
$\deg D_0>0$. We have $A(a)=0$ in the contracted case and
$A(-1)=\chi(D_+)-\deg D_+>0$ in the retained case.

If $|S|\ge3$, in fact $A(-1)\le0$. Write $s_0$ for the number
of nonintegral outer coefficients. Every extra marked point
with integral outer coefficient lowers the bound for $A(-1)$ by at
least one, since a strictly greater fraction $\ell/k$ above an integer $d$ satisfies
$1-1/k+\ell/k-d\ge1$. Hence
\[
  A(-1)\le\chi(D_0)-\deg D_0-(|S|-s_0).
\]
For $s_0\le2$ this is strictly negative. For $s_0=3$ the positive
Euler inequality gives precisely the four spherical triples
listed after Theorem~\ref{th:main}. For $(2,2,n)$ the two half-integral
coefficients sum to one, so $\deg D_0$ is a positive multiple
of $1/n=\chi(D_0)$. For the other triples $\chi(D_0)$ is the
reciprocal of the least common multiple of the three denominators.
Again $\deg D_0\ge\chi(D_0)$. This proves the assertion.
Consequently $C$ cannot be retained. In the modified case
$a=-1$ is impossible as well. To see this in the only remaining
case, $s_0=3$, observe that $t_{P1}>-1$ for a modified arm would
make the maximum at $-1$ strictly exceed the outer term.
We conclude
\[
                 -1<a<0 .
\]
In particular the central vertex is singular by its negative
discrepancy in \eqref{eq:discr}. If no ray were added, contracting
$C$ would give the unmodified quotient, already in A. Thus the
geometric list, with the stated equivalence tests, is exhaustive.

The preceding slope computation also shows that $A>0$ on
$(a,\infty)$, with positive linear growth at infinity.
Consequently $\int_a^\infty tA(t)e^{-ct}\,dt$ is strictly decreasing
for $c>0$, with limits $+\infty$ and $-\infty$ at the two ends.
This proves that \eqref{eq:measure} is well defined.
The numbers $\alpha_P$ are positive. In fact convexity gives
$\alpha_P\ge u_P(0)\ge0$, and if $u_P(0)=0$ at a mark, there
is a nontrivial corner at zero.

\section{Isometries and the first two classes}\label{sec:jets}
\subsection{Why the metric has the maximal rank}\label{sec:mat}
With a modified model fixed, let $K$ be the compact group of $f$-preserving holomorphic isometries.
The identity component of the automorphisms commuting with $W$ is
linear algebraic. Indeed, on the base lift to weighted polynomial
maps commuting with $W$ and $\Gamma$, preserving the finite jet
ideal, modulo a finite kernel. Positivity of the two weights makes
the possible monomials finite. The argument also works for irrational
weight ratio, in which case the closure already has rank two.

\begin{proposition}\label{prop:rank}
On a modified model carrying a shrinker the rank of $K^0$ is the
holomorphic rank of Section~\ref{sec:equivalence}. A maximal
compact torus of $K^0$ contains the flow of $JV$.
\end{proposition}
\begin{proof}
Since $K$ preserves $f$ and $J$, the flow of $JV$ is central in $K^0$.
Let $d\mu=e^{-f}\vol_g$ and $H=f-\log\det g$ in a holomorphic chart.
Then $H_{i\bar j}=g_{i\bar j}$. For a commuting holomorphic
$(1,0)$-field $U$ set
\[
 u=-\Div_\mu U=UH-\partial_iU^i,\qquad
 P v=\nabla^{1,0}v,\qquad L v=-\Div_\mu(Pv).
\]
Thus $Pu=U$, $Lu=u$ and $u$ is $JV$-invariant, so $Lu=-\Delta_f u/2$.
For the invariance, $JV$ preserves $\mu$ and commutes with $U$.
To see that $u$ is square integrable, use the annuli of
Theorem~\ref{th:ac}. We have $\delta_L^*U=U$ since $U$ is
holomorphic and commutes with $W$. On dilates of a fixed closed
annulus this gives $|U|_g=O(L)$ and $|\nabla U|_g=O(1)$ by smooth
convergence of $L^{-2}\delta_L^*g$. Equations~\eqref{eq:basic}
and \eqref{eq:ftau} imply $|df|=O(L)$ and $f\asymp L^2$ there.
Consequently $|u|=O(1+f)$, which belongs to $L^2(\mu)$ by
the quadratic growth and volume bound~\cite[Propositions 3.9--3.10]{LZ}.

On invariant smooth functions the weighted Bochner identity is
\begin{equation}\label{eq:bochner}
 \bar\partial_\mu^*\bar\partial Pv=P(Lv)-Pv .
\end{equation}
It follows by commuting derivatives in normal coordinates, with
curvature term $\Ric+\partial\bar\partial f=g$ in components.
For a real invariant $L^2(\mu)$ eigenfunction $Lv=v$, testing
the equation against $\chi^2v$ with distance cutoffs gives
$Pv\in L^2$. Testing \eqref{eq:bochner} against $\chi^2Pv$
then gives $\int\chi^2|\bar\partial Pv|^2\,d\mu\le
4\int|d\chi|^2|Pv|^2\,d\mu$. Exhaustion proves holomorphicity.
Apply this to the real and imaginary parts of $u$. Each
$J\nabla v$ is a complete Killing field preserving $f$.
Thus the complex Lie algebra of the centralizer is the
complex span of $\operatorname{Lie}K$. This complexification is
direct, since a field and its $J$-multiple both Killing would be
parallel, and a parallel field preserving $f$ vanishes by
\eqref{eq:sol}. Hence $K^0$ is a compact real form. The algebraic
centralizer contains a maximal torus of the rank computed in
Section~\ref{sec:equivalence}. Indeed, start the jet construction
with the full compact closure of the $JV$-flow, already linear
by Lemma~\ref{le:linear}. The averaging polynomial commutes with
this closure and hence with $W$. Pulling back the resulting torus
therefore gives a torus in the centralizer. In rank one the
commuting holomorphic fields are precisely
the multiples of $W$, since a compact Lie algebra of rank one with a
nonzero central element is one-dimensional.

For the rank assertion more explicitly, let $\mathfrak s$ be the
Lie algebra of a maximal compact torus in $K^0$. Its centralizer
in $\operatorname{Lie}K$ is $\mathfrak s$. By complexification
the centralizer in the complex Lie algebra is $\mathfrak s_\C$.
The Zariski closure of the compact torus is a torus, so any
algebraic torus containing it has dimension exactly $\dim\mathfrak s$.
Conjugacy of maximal algebraic tori gives the assertion. The jet
linearization can be made while keeping the original compact
torus linear. In particular a maximal compact torus of isometries
in rank two may be used for the toric coordinates. Indeed it
commutes with $W$ and hence acts by weighted polynomials. Its
averaging map has derivative the identity, commutes with the
contracting flow and is globally invertible by contraction.
\end{proof}

\subsection{The Gaussian case and smooth surfaces}
By Theorem~\ref{th:ac} an unmodified quotient lifts to a Gaussian.
Its potential has a unique center, fixed by the finite group.
The action in centered Euclidean coordinates is linear. The
derivative of a conjugating map at the fixed point identifies the
representations, and polar decomposition gives unitary equivalence.
This proves A.

If $X$ is smooth, each
exceptional component has self-intersection at most $-1$ and
negative canonical degree. Adjunction gives a smooth rational
$(-1)$-curve. Two such components cannot meet by negative
definiteness, since their $2$-by-$2$ principal minor would be
nonpositive. Connectedness leaves just one, whose contraction
is smooth. Thus the base is smooth and the only modified smooth
model is the ordinary blowup, with the FIK metric by \cite[Theorem E(3)]{CDS}.

\subsection{The moment polygon of a toric solution}
For rank two choose a maximal compact torus as just proved and its
algebraic complexification. With the convex sign convention the support function of $-K_X$
takes value $1$ on each primitive ray. Strict convexity across each
interior ray is equivalent to positive degree on the corresponding
compact curve, or to irredundancy in \eqref{eq:poly}. In logarithmic
coordinates $x_i=\log|z_i|^2$ on the dense torus, use the invariant
logarithmic volume frame. The weight $\phi=f-2-\log\det g$ in that
frame satisfies
\[
 \det D^2\phi=e^{\langle \xi,\nabla\phi\rangle-\phi},
 \qquad \langle \xi,\nabla\phi\rangle=f-2 .
\]
Here $\xi$ is the real soliton direction and the density convention
uses the complex coordinate volume, so constant frame factors
are absorbed in $\phi$. The moment map $\nabla\phi$ extends
properly since its $\xi$-component is proper. Indeed, components
are the negative weighted divergences of the holomorphic generators.
Along each toric divisor the corresponding component is $-1$
by the normal weight. For example the component of the moment map along $\xi$ is
$-\Div_{e^{-f}\vol_g}W=f-2$, since the real weighted divergence
of $V$ is $4-2f$ and that of $JV$ is zero. The finite boundary
of the open orbit image comes from the remaining orbits by
properness. In the logarithmic variables the derivative of $\phi$ along
$v_i$ is strictly increasing along that line. At the negative
end its limit is $-1$, as the corresponding ray approaches
the open part of the divisor. Thus the image is in
$\mathcal P^\circ$. Properness and the boundary values make it
relatively closed there, so it equals $\mathcal P^\circ$. Change of
variables and integration of $\partial_i e^{-\phi}$ give
$\int_{\mathcal P} y e^{-\langle\xi,y\rangle}dy=0$ (the integrable density
has exponential tails by convexity). This determines $\xi$ uniquely.

Conversely, the polygon in \eqref{eq:poly} is simple, rational,
and has a full-dimensional pointed recession cone. Its normals
are primitive, although adjacent pairs need not form a lattice
basis. Section~\ref{sec:toric} proves existence, completeness and
uniqueness up to the action of the complexified torus. For two
shrinkers on biholomorphic toric models, Proposition~\ref{prop:rank}
and the jet argument of
Section~\ref{sec:equivalence} first identify their maximal compact
tori by a biholomorphism. The toric uniqueness statement then
applies. This proves B subject only to the exhaustion argument
given below.

\section{Circle reduction and the soliton measure}\label{sec:speed}
We now work with class C, initially imposing all the conditions
except \eqref{eq:test}. In rank one the closure of the $JV$-flow
is the unique maximal circle up to conjugacy of the action as
in Section~\ref{sec:equivalence}. After transport to this model,
$V=cV_0$ with $c>0$ by attraction. Here $a_\lambda$ denotes the
effective positive action, $Y_0$ its
circle generator of period $2\pi$, and
$V_0=-JY_0$, $W_0=V_0^{1,0}$.
We give the reduction also for finite cyclic compact approximations,
since they will be used to prove sufficiency.

\subsection{Closing the end}
The punctured base is a punctured orbifold line over a compact
orbifold curve with coarse space $\PP^1$. Indeed take the weighted
projective quotient by the lifted action and then the finite group,
removing the generic kernel. In local slices the action multiplies
a fiber coordinate $w_{\rm out}$. Attaching the zero section of the
inverse line at $v=1/w_{\rm out}=0$ gives a projective orbifold $Z$
with divisor $D$. We take $N$ to range over positive integers
relatively prime to all the integers $k_{Pi}$ in the marked lists.
Throughout the compact approximation argument, limits in $N$ are
taken along this unbounded set. Form $Z_N$ using $[X/\mu_N]$ on
the interior and $v^N$ as normal coordinate at infinity, with
the induced finite slice group. Locally a slice element
$(\zeta,\zeta^b)$ on $(u,v)$ acts as $(\zeta,\zeta^{Nb})$
on $(u,v^N)$.

These compactifications have at most isolated orbifold points.
Indeed, the fixed locus in $X$ consists of the contracted vertex
and the intersection points of adjacent divisors in the local fans.
Elsewhere the circle stabilizer has order one or $k_{Pi}$, as
computed below, so $\mu_N$ acts freely. At infinity the slice
group over $P$ has order $k_{P0}$. It acts faithfully on the
base parameter and on $v$ by the coprimality of $k_{P0}$ and
$\ell_{P0}$. Since $\gcd(N,k_{P0})=1$, its action on $v^N$ is
still faithful.
For the finite map $p_N:Z\to Z_N$, the only ramification
in orbifold charts is the order $N$ map normal to $D$. Hence
\begin{equation}\label{eq:ram}
                 p_N^*(-K_{Z_N}^{\rm orb})=-K_Z^{\rm orb}+(N-1)D .
\end{equation}
All canonical bundles in the sequel are orbifold bundles.

After lifting the circle by an isogeny we may choose coprime
positive integers $p,q$ so that $\lambda$ acts upstairs by
$T_\lambda=\operatorname{diag}(\lambda^p,\lambda^q)$ commuting
with $\Gamma$. An irreducible representation forces $p=q=1$.
If
$\{\lambda:T_\lambda\in\Gamma\}=\mu_d$, the collar has the presentation
\[
 (v,u)\longmapsto(\lambda^{dN}v,T_\lambda\gamma u),\quad u\ne0,
 \qquad (\lambda,\gamma)\in(\Cs\times\Gamma)/
             \{(\lambda,T_\lambda^{-1}):\lambda^d=1\}.
\]
This also proves the chart assertions when $\Gamma$ is nonabelian.
The coarse completion is a finite quotient of a weighted projective
compactification modified by the ideal at $o$. Hence it is projective
and $D$ pulls back an ample rational class on the compactified base.
By relative ampleness and \eqref{eq:ram}, $-K_{Z_N}$ is positive
for all sufficiently large $N$. The restriction of
$-K_Z^{\rm orb}$ to every contracted curve is positive by
\eqref{eq:fano}. Thus adding a sufficiently large multiple of
$D$ gives an ample rational class, and ampleness descends along
the finite coarse map. Here one can pass from an ample
coarse rational class to smooth positive orbifold curvature as
follows. Start with a Fubini--Study metric on a descending power.
Choose finitely many uniformizing balls with unitary
groups, and a partition of unity $\chi_i$ subordinate to these
balls pulled back from smooth cutoffs in the ambient projective
space. Add a small positive multiple of $\sum\chi_i|u_i|^2$ in
the local chart coordinates to the weight. In every null direction
of the initial form the first and mixed second derivatives of each
$\chi_i$ vanish in that direction. The correction is therefore
strictly positive on the null space. Compactness gives positivity
for a sufficiently small multiplier. Average over the circle.

\subsection{Slice formulas}
A smooth invariant anticanonical weight $\psi$ is specified by
a density $e^{-\psi}$. In a local volume frame $\Theta$ the density
is $e^{-\psi_\Theta}|\Theta|^2$, with the usual complex volume
convention. In particular if $\Theta=J_0\Theta'$ then
$\psi_{\Theta'}=\psi_\Theta-\log|J_0|^2$. Write
\[
 \omega_\psi=\ddc\psi,\quad h_\psi=-\Div_{e^{-\psi}} W_0,\quad
                         dh_\psi=-\iota_{Y_0}\omega_\psi .
\]
At a fixed point $h_\psi$ is minus the sum of the tangent weights
in a uniformizer. On $Z_N$ we use the original generator from $X$,
so the maximum is $N$ at infinity. Integrals on its interior will
always be pulled back to $X$ (multiplication by $N$).

The rational quotient by the positive action is $\PP^1$. Choose a
rational coordinate $z$ on it and a rational semi-invariant $w$
of weight one. Such a $w$ exists because the generic orbit is a
split $\Cs$-torsor over $\C(z)$, or by taking products and quotients
of eigenfunctions of relatively prime weights. Off finitely many
fibers these give product coordinates. Set
\[
 r=\log|w|^2,\qquad \Theta=dz\wedge dw/w,\qquad
       \psi_r=h_\psi,\quad \psi_{rr}=\tfrac12|\nabla h_\psi|^2 .
\]
We suppress the frame in the last identities. In fact for a
local expression $W_0=W_0^j\partial_j$, the canonical Hamiltonian
is $W_0(\psi)-\partial_j W_0^j$ in a coordinate volume frame.
Differentiating in $\bar z$ gives $g_{i\bar j}W_0^i$. Reality
follows from invariance of the density. These identities also
explain why the Hamiltonian is independent of the additive
normalization of $\psi$. For a positive
weight on $Z_N$ let $a$ be the minimum of $h_\psi$.
The fixed components inside $X$ and their values are independent
of $N$. In particular $a<0$, by positivity of normal weights at
the minimum. The image is $[a,N]$. At a regular level $t$,
the orbits whose intervals contain $t$ form a Zariski open $U_t$.
Indeed the two end limits are determined by extremal nonzero
weights in an equivariant projective embedding, and the moment
strictly increases on a nonfixed orbit. These endpoint conditions
are constructible and $U_t$ is open by transversality. Its closed
constructible complement is algebraic. The level quotient $B_t$
is a compact orbifold curve with coarse space $\PP^1$. To see this,
the real flow identifies $U_t$ with the level times $\R$, giving
a proper locally free complex action. The quotient contains the
ordinary rational quotient as a dense open curve. More
explicitly, compute on the interior cover $X$, using the original circle.
In each local fan the generic orbit on the divisor associated to
$(k_i,\ell_i)$ has circle stabilizer of order $k_i$.
Indeed the image of $(0,1)$ in the quotient lattice
by this primitive ray has index $k_i$. This description gives
the same reduction on $Z_N$ since we quotient first by the
subgroup $\mu_N$ and then by the residual circle. At the adjacent fixed point the
components of $(0,1)$ in the ray basis are
$(-k_i,k_{i-1})/\delta_i$. Thus its Hamiltonian value is $t_i$.
The intervals on the chain of orbit divisors run consecutively
from the minimum to the maximum, and exactly one meets any
regular level. This also identifies the coarse quotient with
$\PP^1$ across the finitely many marked fibers. The same
description applies to a positive weight on $X$ with $h$ proper
and tending to infinity, replacing the upper endpoint by infinity.

On $B_t$ set $\beta_t=\inf_r(\psi_\Theta-tr)$. In orbit slice frames
it is a smooth weight, whose curvature is the Schur complement
of $\psi_{rr}$ in the complex Hessian. At $P\in\PP^1$ take a local
base coordinate vanishing at $P$ in place of $z$. If $E$ is the
invariant prime divisor through the corresponding orbit, compute
the following orders at a generic point away from crossings. Put
$k_E=\ord_E z$, $l_E=\ord_E w$, in an orbifold chart. The slice
has $z=u^{k_E}$ and $w=u^{l_E}w_{\rm loc}$ up to units. Thus
\begin{equation}\label{eq:a}
 a_P(t)=\frac{k_E-1-l_Et}{k_E},\qquad
        \beta_t=a_P(t)\log|z|^2+\text{a bounded local weight}.
\end{equation}
Equivalently take the maximum of the displayed affine expressions
over the invariant vertical primes above $P$ in $X$. In fact
$\beta_t+tr\le\psi_\Theta$ forces $k_E a_P+l_Et\ge k_E-1$
on every such prime, with equality at the one meeting the level.
Only finitely many exceptional fibers or zeros and poles of the
trivialization contribute. These formulas define continuous
piecewise affine functions across the walls. The ordinary point
at $z=\infty$ is treated with the local base differential there.
Replacing $w$ by a rational multiple adds a linear term in $t$
to each coefficient, leaving its mean at mean-zero measures
unchanged.

Write $D_c=\ddc/(2\pi)$ and let $\eta=D_c\log(1+|z|^2)$ be the
probability Fubini--Study form. Put $\ell_P=\log d_{\rm chord}(z,P)^2$,
so $D_c\ell_P=\delta_P-\eta$, $\int\ell_P\eta=-1$. With
$B=2\log(1+|z|^2)$ in the affine volume frame we have
\begin{equation}\label{eq:red}
 \beta_t=B+\sum_P a_P(t)\ell_P+\phi_t,\quad
 \gamma_t=A(t)\eta+D_c\phi_t,\qquad A(t)=2-\sum_Pa_P(t).
\end{equation}
Here $\gamma_t$ is the reduced form divided by $2\pi$, with
the logarithmic atoms removed. The remainder $\phi_t$ is smooth
on the orbifold curve and continuous on its coarse space.
In particular $A>0$ in the open interval, also at interior
walls by concavity. At the upper end its slope is $D^2>0$ (computed on $Z$) by
the circle bundle degree, equivalently by the outer slice
formula for the line of degree $-D^2$. For the slope, along the zero section at
infinity the meromorphic coefficient of the fiber function $w$
is a section of the dual of the negative orbifold line. Its
orbifold divisor degree is $\sum_P l_{E,\rm out}/k_{E,\rm out}=D^2$.
The lower endpoint is the least of the negatives of the sums of
tangent weights at the fixed components in $X$.

To compare with \eqref{eq:A}, every vertical valuation listed at
$P$ contributes the expression $1-1/k_{Pi}-d_{Pi}t$. Thus $a_P=u_P$
at the marks, $a_Q=-bt$ in the normalized trivialization, and the
other functions vanish. The upper slope is $\deg D_0$. Here $B$
in \eqref{eq:red} denotes a reference weight, whereas in the
algebraic construction it denoted the base curve.

For class C the fixed point obtained by contracting $C$ is the
minimum, since it has an attracting open neighborhood. It attracts
the ordinary orbits as $\lambda\to0$. Equivalently, the infimum
of $h_\psi$ along each of these orbits is its value there. Since their union is dense,
continuity gives the assertion everywhere.
The anticanonical weight at the central
vertex is $-\chi(D_+)/\deg D_+$. This follows either from the
zero of the reduced area or from the discrepancy in
\eqref{eq:discr}. Indeed a homogeneous local generator of $mK_{Y(D_+)}$
of weight $\lambda$ pulls back at the generic point of $C$ as
$h(z)w^\lambda(dz\wedge dw/w)^m$. Its order there is
$\lambda-m=m(\chi(D_+)/\deg D_+-1)$. Thus $\lambda/m$ is
$\chi(D_+)/\deg D_+$, and $h_\psi$ there is $-\lambda/m$.

For an invariant function $u$ change variables from $r$ to $t=h_\psi$.
Writing $u_t$ for restriction and descent to $B_t$ gives
\begin{equation}\label{eq:dh}
  \int_X u e^{-ch_\psi}\frac{\omega_\psi^2}{2}
       =(2\pi)^2\int_a^{b_*} e^{-ct}\int_{\PP^1}u_t\gamma_t\,dt ,
\end{equation}
where $b_*=N$ or $\infty$. Indeed $dt=\psi_{rr}\,dr$ along an orbit
and the determinant is $\psi_{rr}$ times its Schur complement.
Exceptional levels have measure zero.

For a rank-one shrinker $V=cV_0$ use the weight
$e^{-\psi}=e^{-(f-2)}\omega^2/2$. Then $\ddc\psi=\omega$ and
$c h_\psi=f-2$ by \eqref{eq:basic}. Integration of $\Delta_f f$
gives zero mean for $t$, using distance cutoffs and polynomial
volume growth \cite{LZ}. The analogous condition on $[a,N]$ defines
$c_N$. The integral of $t A(t)e^{-st}$ decreases strictly in $s$,
is positive at zero for $N$ large (infinite for $b_*=\infty$)
and becomes negative for large $s$. Hence $c_N\to c>0$ and all
polynomial moments of the probabilities $\sigma_N$ converge to
those of $\sigma$. A strict gap in \eqref{eq:test} persists uniformly
under truncation. Each $\alpha_P\ge0$ by convexity and $a_P(0)\ge0$.

In particular \eqref{eq:test} is equivalent to
\begin{equation}\label{eq:testpoint}
 \int\big(a_P(t)+A(t)/2\big)\,d\sigma(t)<1
                       \qquad(P\in\PP^1).
\end{equation}
Indeed $\int A\,d\sigma=2-\sum_P\alpha_P$ and there is at least
one positive $\alpha_P$.
\subsection{Reference weights and reduced energy}
In the frame $\Theta$ put
\[
 b_t^0=B+\sum_P a_P(t)\ell_P,\qquad L_t=b_t^0+tr .
\]
The weights $L_t$ are plurisubharmonic on the principal set.
For regular $t$ they extend across its complement since
$b_t^0-\beta_t$ is bounded on $B_t$ and $\beta_t+tr\le\psi_\Theta$.
For finite $b_*$ use any positive reference on $Z_N$.
On a compact core, relative to smooth volume frames, $L_t$ is
bounded above by $C(1+|t|)$ for all $t\ge a$. On a fixed $Z_N$
the corresponding bound on $[a,N]$ depends on $N$. Indeed take
a common log resolution of the rational functions and volume frame
in finite charts, principalizing the base ideals of sums of squares
as well. In smooth frames $L_t$ becomes a sum of multiples of
$\log|u_i|^2$ plus a smooth term of size $O(1+|t|)$. Each
coefficient is nonnegative by the fixed-$t$ upper bound, including
at endpoints by continuity. On $Z_N$ include the volume Jacobian
of $v\mapsto v^N$. This proves the bounds and extension at walls.
In an outer slice relative to $du\wedge dw_{\rm out}/w_{\rm out}$,
\begin{equation}\label{eq:outer}
 L_t\le t r_{\rm out}+C(1+|t|),\qquad
 L_t=t r_{\rm out}+O(1+|t|)\quad(t\text{ above the last wall}),
\end{equation}
where $r_{\rm out}=\log|w_{\rm out}|^2$. The residual log coefficient
$k_E(a_P-a_{P,\rm out})$ is nonnegative and vanishes in the last
chamber. All estimates use finitely many smaller slice charts.

Write $\bar u=\int u\eta$, $Q(u)=\int\mathrm i\partial u\wedge
\bar\partial u/(2\pi)$. For a smooth invariant positive weight on
a compact approximation define
\begin{equation}\label{eq:E}
 \mathcal E_N(\psi)=\int\left(\bar\phi_t-\frac{Q(\phi_t)}{2A(t)}\right)
 d\sigma_N(t),\qquad
 \mathcal D_N(\psi)=-\log\int_X e^{-\psi}-\mathcal E_N(\psi).
\end{equation}
For weights on the reduced curve with the same logarithmic part set
\[
 E_t(u,v)=\tfrac12\int(u-v)(\gamma_u+\gamma_v),\qquad
 \int(u-v)\gamma_u\le E_t(u,v)\le\int(u-v)\gamma_v .
\]
The curvatures omit the atoms. Integration by parts gives the
inequalities and the cocycle identity. In particular
$E_t(\beta_t,b_t^0)=A\bar\phi_t-Q(\phi_t)/2$.
For a fixed compact weight the bound on $L_t$ gives a uniform
lower bound for $\phi_t$. Its mean is bounded above by evaluating
the infimum at $r=0$ and integrating the logarithmic terms. Indeed the rational
section $w=1$ extends to the proper coarse compactification of
the target. After a finite local base change its comparison
with regular volume frames has at worst logarithmic growth.
The Green formula
$\phi_t(z)-\bar\phi_t=\int(\ell_P(z)+1)\,d\gamma_t(P)$ gives
$\sup\phi_t\le\bar\phi_t+A$, hence also $Q(\phi_t)=O(A)$.
The integrals are therefore finite through the walls.
Differentiation at the minimizing radius gives
$\dot\beta_t=(\dot\psi)_t$. By the energy inequalities and
\eqref{eq:dh}, the first variation of $\mathcal E_N$ is integration
of $\dot\psi$ against the probability proportional to
$e^{-c_N h_\psi}\omega_\psi^2$. Bounded variation of weights
justifies integration through the walls. Addition of a constant
adds that constant to $\mathcal E_N$. Pullback by $a_{\exp(s/2)}$ changes $\beta_t$
by $s t$ and preserves $\mathcal E_N$. Both preserve $\mathcal D_N$.

\section{Uniqueness and necessity of strict balance}\label{sec:necessity}
The two assertions in this section have a common proof. A
comparison on the reduced curves bounds the initial slope of the
logarithmic mass. Applying the comparison in both directions gives
uniqueness. Concentrating the reduced areas at one point gives
the weak balance inequality. In each argument the equality case
is decided by a second variation at the smooth initial soliton,
even though the intermediate weights may be nonsmooth.
\subsection{Growth of a given noncompact solution}
On the end of a shrinker,
\begin{equation}\label{eq:growth}
       f\asymp e^{r_{\rm out}/c},\qquad
       \psi_{\rm out}\asymp e^{r_{\rm out}/c}.
\end{equation}
Indeed $V=2c\partial_{r_{\rm out}}$ in each outer slice, so its
time-$\log L$ map changes $r_{\rm out}$ by $2c\log L$.
Use \eqref{eq:ftau} on a compact band of nonzero fibers and
then integrate $\partial_{r_{\rm out}}\psi_{\rm out}=(f-2)/c$.
The constants can be taken uniform on a finite family of smaller
slice charts.
In particular, by \eqref{eq:outer} and the compact core bound,
\begin{equation}\label{eq:basebound}
 L_t-C(t)\le\psi,\qquad C(t)=C(1+|t|)\log(2+|t|).
\end{equation}
The reduced energy relative to $b_t^0$, divided by $A$, has
absolute value $O(1+C(t))$ by the energy inequalities, the lower
bound $\phi_t\ge-C(t)$ and the upper bound for the mean obtained
by evaluating at $r_{\rm out}=0$ on outer slices. There $r$ and
the change of volume frame have only logarithmic singularities
on the base.

\subsection{The logarithmic mass and its initial slope}
Let $\psi$ be a soliton weight on $X$ or on $Z_N$, normalized by
$e^{-\psi}=e^{-c h_\psi}\omega_\psi^2/2$. In the compact case
we write $c=c_N$ and use the integration convention of
Section~\ref{sec:speed}. For $u\in\R$ denote by $\mathcal T_u$
the pullback under $a_{\exp(u/2)}$, acting on weights by pullback
of their densities. In the invariant volume frame $\Theta$ this
amounts to replacing $r$ by $r+u$.

Fix $L>0$. Let $\psi'$ be a circle-invariant locally bounded
plurisubharmonic weight on the same space. Throughout this
subsection we require constants $C,D\ge0$ such that
\begin{equation}\label{eq:endpoint}
    \mathcal T_{-CL}\psi-DL\ \le\ \psi'\ \le\
    \mathcal T_{CL}\psi+DL .
\end{equation}
We record how the three applications meet this hypothesis.
\begin{enumerate}[label=\textup{(\roman*)}]
\item If the difference of the weights is bounded, take $C=0$.
This covers the comparison on each fixed $Z_N$.
\item Suppose both weights come from complete solitons on $X$
with the same primitive positive action and speed $c$. By
\eqref{eq:growth}, in the outer frames both weights lie between
$m e^{r_{\rm out}/c}$ and $M e^{r_{\rm out}/c}$ sufficiently far
out, for some $0<m<M$. Choose $C$ with $M e^{-CL/c}<m$.
Then $\mathcal T_{-CL}\psi\le\psi'$ and
$\mathcal T_{-CL}\psi'\le\psi$ sufficiently far out. Increasing
$D$ on the remaining compact set gives \eqref{eq:endpoint}.
\item The test weights of Proposition~\ref{prop:necessity}
satisfy $\psi\le\psi'\le\mathcal T_{CL}\psi+DL$ with $C,D$
independent of $L$. Since $\psi_r=h_\psi\ge a$, increasing
$D$ to ensure $D+Ca\ge0$ gives the other inequality in
\eqref{eq:endpoint} uniformly in $L$.
\end{enumerate}

This control at infinity matters. On an ordinary orbit, the pullback
$\chi$ of a smooth positive invariant weight on a fixed compactification
$Z_M$ satisfies $\chi_r\le M$. If we used $\chi$ as the terminal
weight on $X$, joint convexity in $(s,r)$ would bound any invariant
subgeodesic $U$ with these endpoint upper bounds by
\[
 U_s(r)\le (1-\lambda)\psi(r_0)
 +\lambda\chi\bigl(r_0+(r-r_0)/\lambda\bigr),
 \qquad \lambda=s/L .
\]
For $\psi_r(r_0)>M$ and $r>r_0$ the upper limit as $s\downarrow0$
is at most $\psi(r_0)+M(r-r_0)<\psi(r)$. Thus local boundedness of
the terminal weight alone does not give the desired initial value.

On the strip $0<s=\Rea\tau<L$, let $\Psi$ be the upper
semicontinuous regularization of the supremum of jointly
plurisubharmonic weights, periodic in $\Ima\tau$, with boundary
upper bounds $\psi,\psi'$ at $0,L$, respectively. We take the
envelope on $X$ in the open case and on $Z_N$ in the compact case.
The ordinary chord is an upper bound by the maximum principle
on the annulus. The envelope is invariant under both circles
by invariance of the defining family. On an ordinary orbit,
plurisubharmonicity in the logarithmic coordinates therefore
gives joint convexity in $(s,r)$.

\begin{lemma}[Convexity of logarithmic mass]\label{lem:convex}
Under \eqref{eq:endpoint} the envelope has initial value $\psi$
and satisfies
\begin{equation}\label{eq:stripbarrier}
    \mathcal T_{-Cs}\psi-Ds\ \le\ \Psi_s\ \le\
    \mathcal T_{Cs}\psi+Ds, \qquad 0<s<L .
\end{equation}
Write $F(s)=-\log\int e^{-\Psi_s}$ and
$F(0)=-\log\int e^{-\psi}$. Then $F$ is finite and convex on
$[0,L)$, and
\[
 F'_+(0)=\frac{\int\alpha e^{-\psi}}{\int e^{-\psi}},
 \qquad \alpha=\partial_s^+\Psi_0 .
\]
\end{lemma}
\begin{proof}
The lower bound in \eqref{eq:stripbarrier} is a competitor. It is
the pullback by the holomorphic family $a_{\exp(-C\tau/2)}$
with the linear term $-Ds$ added. Circle invariance makes this
weight independent of $\Ima\tau$. For the upper bound apply
convexity on the segment from $(0,r+Cs)$ to $(L,r-C(L-s))$.
At the second endpoint \eqref{eq:endpoint} gives the upper
bound $\psi(r+Cs)+DL$. Interpolation gives $\psi(r+Cs)+Ds$
at $(s,r)$. The inequalities extend across the omitted analytic
set in local frames by the submean property.

On $X$ put $x_u=a_{\exp(u/2)}x$. Then
\[
 \frac{d}{du} f(x_u)=\frac{|\nabla f|^2(x_u)}{2c}
       \in[0,f(x_u)/c],\qquad
 \frac{d}{du}(\mathcal T_u\psi)(x)=\frac{f(x_u)-2}{c}.
\]
Consequently $|\mathcal T_u\psi-\psi|\le C_0|u|(1+f)$ for
$|u|\le1$. The same estimate holds on each fixed compact
approximation by smoothness. It follows that
\begin{equation}\label{eq:stripinitial}
           |\Psi_s-\psi|\le C_1s(1+f)
           \quad\text{for sufficiently small }s>0 .
\end{equation}
Here $C_1$ and the range of small $s$ can be chosen independently
of $L$ when the initial soliton and the constants in
\eqref{eq:endpoint} are fixed, subject to $s<L$.
Convexity in $s$ gives the right derivative pointwise. For
$C_1s\le1/2$, the absolute value of the difference quotient of
the densities is bounded by
$C_2(1+f)e^{f/2}e^{-\psi}$. This is integrable by
\eqref{eq:basic} and polynomial volume growth, or by compactness.
Differentiating at zero gives the stated formula. On every fixed
strip of finite length the lower barrier gives a common integrable
majorant for the densities, by \eqref{eq:growth} in the outer
frames and smoothness on the compact core. Hence $F$ is finite
and continuous on $[0,L)$.

For convexity, work on a small disk of radius $R$ in the strip.
Remove finitely many base points so that the principal open
set is a product of a punctured
projective line with $\Cs$, with nowhere vanishing volume form
$\Theta$. On the compact quotient use $w^N$ in place of $w$ and
the descended logarithmic differential $d(w^N)/(Nw^N)$.
This product is Stein. Use
the sharp extension theorem of Guan--Zhou in
\cite[Theorem 0.1]{Ohsawa} on the product with the disk. Applied to
the volume frame at the center $\tau_0$, with defining function
$\tau-\tau_0$ and auxiliary weight $-\log R^2$, it gives a holomorphic $G$, equal to one on the central
slice, with
\[
 \int_{|\tau-\tau_0|<R}\int |G|^2 e^{-\Psi_s}\,dA(\tau)
                  \le\pi R^2\int e^{-\Psi_{\Rea\tau_0}}.
\]
Here the constant $2\pi$ for holomorphic forms becomes $\pi$
because $\mathrm i\,d\tau\wedge d\bar\tau=2\,dA(\tau)$. The
factor $N$ for a cyclic quotient multiplies both sides equally.
Local $L^2$ removability in finite charts extends $G$.
Circle averaging does not increase the integral and gives a function
of $\tau$ alone. Invariant holomorphic functions are constant by
contraction on the base, or by compactness. The submean inequality
for the logarithm of the averaged holomorphic function's modulus,
and Jensen's inequality, prove subharmonicity of $F(\Rea\tau)$.
Explicitly, writing $M(\tau)=\int e^{-\Psi_s}$ and $g$ for
the averaged extension, and denoting normalized disk integration
by $\mathbb E$, gives $g(\tau_0)=1$ and
$\mathbb E |g|^2 M\le M(\tau_0)$ on the disk. Hence
$\mathbb E\log M \le \log M(\tau_0)-\mathbb E \log|g|^2\le\log M(\tau_0)$.
Since $F$ is continuous and depends only on $\Rea\tau$, this
disk inequality proves convexity, including at the initial endpoint.
\end{proof}

\begin{lemma}[Comparison on reduced curves]\label{lem:slope}
Let $\psi,\psi'$ and $\Psi_s$ be as in Lemma~\ref{lem:convex}.
For each regular $t$ let $b'_t$ have the same logarithmic terms
as $\beta_t$, semipositive reduced curvature after removal of
these terms, and continuous bounded difference from $\beta_t$.
Suppose $b'_t+tr\le\psi'$ and the energy quotient on the right
below is measurable and integrable. Then
\begin{equation}\label{eq:slope}
 F'_+(0)\ \ge\ \frac1L\int \frac{E_t(b'_t,\beta_t)}{A(t)}
                                     \,d\sigma(t).
\end{equation}
In the compact case take $\sigma_N$ in place of $\sigma$.
\end{lemma}
\begin{proof}
For a regular $t$ use the coarse curve to form a geodesic between $\beta_t$ and
$b'_t$. More precisely, subtract $b_t^0$ from each, and let
$\varphi_s$ be the bounded envelope on the product of $\PP^1$
and the annulus with these boundary values, relative to the form
$A(t)\eta$ pulled back from $\PP^1$. The endpoints used below
are continuous on the coarse curve and have positive or
semipositive curvature after the atoms have been removed.
Set $b_{s,t}=b_t^0+\varphi_s$. Linear barriers from both endpoints
and the chord give the boundary values and a Lipschitz bound in
$s$ for fixed $t$. The envelope is taken over all subgeodesics,
so it is rotation invariant by uniqueness of the supremum.
Replacing on interior balls, or using the definition of local
maximality, shows that the envelope is maximal after adding a
local potential of $A(t)\eta$. Bedford--Taylor theory~\cite[Proposition 9.1]{BT}
therefore gives
\[
 T^2=0,\qquad T=A(t)\eta+D_{c,z,\tau}\varphi_s,
\]
where $D_{c,z,\tau}$ denotes $D_c$ in all variables. For the
projection $\operatorname{pr}$ to the annulus the energy satisfies
\[
 D_{c,\tau}E_t(b_{s,t},\beta_t)=\tfrac12\operatorname{pr}_* T^2.
\]
Indeed the product rule for the difference of the two potentials
times the sum of the two curvatures gives the difference of the
squares. The square of the fixed pullback vanishes. This identity
for bounded potentials follows by local decreasing approximation
in the Bedford--Taylor products and fiber integration. Lipschitz
dependence fixes the continuous representative of the energy.
Hence $E_t(b_{s,t},\beta_t)=(s/L)E_t(b'_t,\beta_t)$.
The weight $b_{s,t}+tr$ extends across the omitted analytic set
by its upper chord bound and is a competitor. Restricting to
$h_\psi=t$ gives
\[
 \int_{B_t}(\Psi_s-\psi)_t\gamma_t
 \ge \int_{B_t}(b_{s,t}-\beta_t)\gamma_t
 \ge (s/L)E_t(b'_t,\beta_t).
\]
Divide by $s$ and let $s\downarrow0$. The bound
\eqref{eq:stripinitial} justifies passage to the limit on each
level, where $f=2+ct$. Integrate the resulting inequality in $t$
using \eqref{eq:dh} and the derivative formula in
Lemma~\ref{lem:convex}. This proves \eqref{eq:slope} without any
need to choose the reduced geodesics jointly in $t$.
\end{proof}

\subsection{Rigidity at a soliton endpoint}\label{sec:rigidity}
\begin{lemma}[Equality at the initial endpoint]\label{lem:rigidity}
Let $\psi$ be the weight of a complete rank-one soliton on $X$.
Let $\Psi_s$ be a locally bounded jointly plurisubharmonic family
on a strip or half-strip, invariant under the circle on $X$ and
independent of $\Ima\tau$. Suppose it satisfies
\eqref{eq:stripinitial} at $\Psi_0=\psi$ and its logarithmic mass
is affine, $F(s)=F(0)+d s$. Then
\begin{equation}\label{eq:der}
                          \alpha=d+k h_\psi
                      \quad\text{almost everywhere}
\end{equation}
for a real $k$.
\end{lemma}
\begin{proof}
Replace $\Psi_s$ by $\Psi_s-ds$, so $d=0$.
The differentiation argument using \eqref{eq:stripinitial} gives
$\int\alpha e^{-\psi}=0$. Write $v_s=\Psi_s-\psi$ and
$q_s=v_s-s\alpha\ge0$, the last inequality following from
convexity. Since the mass is constant,
\[
 \int q_s e^{-\psi}
    =\int(e^{-v_s}-1+v_s)e^{-\psi}.
\]
The integrand on the right divided by $s^2$ is bounded, for
small $s$, by $C(1+f)^2e^{f/2}$ in the weighted measure.
Dominated convergence gives
\[
 \lim_{s\downarrow0}2s^{-2}\int q_s e^{-\psi}
                    =\int\alpha^2 e^{-\psi}.
\]
Test the positive complex Hessian on
$2\partial_\tau-U$ for a compactly supported $(1,0)$-field $U$.
In distributions,
\[
 \Psi_s''\ge2\Rea(\bar\partial\Psi_s'(\bar U))-
                           (\Psi_s)_{i\bar j}U^i\bar U^j .
\]
Integrate in space against $e^{-\psi}$ and in $u\in(0,s)$ against
$2(s-u)/s^2$. The left side is the preceding difference quotient
by one-variable convexity. More precisely,
$q_s=\int_{(0,s)}(s-u)\,\Psi''(du)$ with the initial right
derivative used in the definition of $q_s$. Thus no boundary
atom is included. This test follows by compact cutoffs
and interior approximation of the triangular kernel, using
positivity on the left. On the right integrate by parts in
space. To justify the limit, on a fixed compact set write
$|\Psi_u-\psi|\le C u$ for $0<u<u_0$ by
\eqref{eq:stripinitial}. For $0<u<u_0/2$ the secants on
$[0,u]$ and $[u,2u]$ bound the one-sided derivatives between
$-C$ and $3C$. These derivatives tend to $\alpha$ as
$u\downarrow0$ by convexity. Dominated convergence, using
$u=sv$ in the normalized triangular average, gives
\[
 2\Rea\int\bar\partial\alpha(\bar U)e^{-\psi}
          -\int |U|^2e^{-\psi}\le\int\alpha^2e^{-\psi}.
\]
Scaling the test field and applying Hilbert space duality shows
that the weak gradient exists and $\|P\alpha\|_2\le\|\alpha\|_2$ in the weighted space.

Conversely \eqref{eq:bochner} implies
$\|Lv\|_2^2=\|\bar\partial Pv\|_2^2+\|Pv\|_2^2$
for compactly supported invariant real $v$ (here $L=-\Delta_f/2$).
The range is dense in the mean-zero invariant subspace, since an
orthogonal function is weakly drift-harmonic by averaging, smooth
by elliptic regularity and constant by the cutoff argument.
Thus $|\langle u,Lv\rangle|\le\|Pu\|_2\|Lv\|_2$ implies
$\|u\|_2\le\|Pu\|_2$ for mean-zero invariant $u$.
Equality for $\alpha$ gives $L\alpha=\alpha$ weakly by variation.
Elliptic regularity and the cutoff argument in
Section~\ref{sec:mat} imply that $J\nabla\alpha$ is Killing and
preserves $f$. It commutes with $JV$. The closure of these two
flows is a compact connected abelian subgroup, hence has rank
one. Therefore their generators are proportional. The zero mean
of $h_\psi$ now gives \eqref{eq:der}, restoring the removed slope.
\end{proof}

\begin{corollary}\label{cor:one-unique}
Two complete shrinkers on the same rank-one model with the same
primitive positive action are related by a dilation.
\end{corollary}
\begin{proof}
Their speeds agree by \eqref{eq:measure}, and their soliton
densities have the same mass by \eqref{eq:dh}. Take $L=1$.
Condition \eqref{eq:endpoint} holds in both directions. Reflection
of the strip interchanges the two envelopes, so the initial
estimate applied at both ends gives the prescribed boundary values.
Let $\beta'_t$ be the reduction of the second soliton. The energy
quotient is integrable by \eqref{eq:basebound}, the bounds following
it and the cocycle identity. Applying Lemma~\ref{lem:slope} in
both directions and using the antisymmetry
of $E_t$ gives
\[
 F'_+(0)\ \ge\ \int \frac{E_t(\beta'_t,\beta_t)}{A(t)}\,d\sigma(t)
               \ \ge\ F'_-(1).
\]
Convexity gives the opposite ordering of the derivatives. Thus $F$
is affine, and equality of endpoint masses makes it constant. The
joint convexity in $(s,r)$ on each ordinary orbit and
\eqref{eq:der} imply $\psi'(r-k)\ge\psi(r)$ almost everywhere.
Indeed the directional derivative at zero is $\alpha-k\psi_r$,
by convergence of radial secant slopes at the smooth endpoint. For example, the difference
quotient in $r$ between $r-ks$ and $r$ at time $s$ is squeezed
between secants on fixed intervals to the left and right. First
send $s$ to zero using the two barriers and then shrink those
intervals.
Smoothness extends the inequality and equality of masses gives
equality everywhere. This is precisely a positive dilation.
\end{proof}

\subsection{Testing one point and excluding equality}
\begin{proposition}\label{prop:necessity}
On a rank-one shrinker with at least three marks, every point of
the reduced curve satisfies \eqref{eq:testpoint}. In particular,
\eqref{eq:test} is necessary.
\end{proposition}
\begin{proof}
Fix $P$, take $z(P)=0$, and use a unitary base coordinate for
$\eta$. We can replace $r$ by $r-\lambda\log|z|^2$ so that near
the outer orbit over $P$ the new radius differs from $r_{\rm out}$
by a bounded smooth term. Take $\lambda=l_E/k_E$ on that outer
slice. This real change is made on the punctured base, using
branches only on the covering strip. It shifts $a_0,a_\infty$
by opposite linear functions of $t$ and leaves $\Theta$ and the
averages unchanged. In a unitary coordinate
$\ell_0-\ell_\infty=\log|z|^2$, so $b_t^0+tr$ is unchanged as
well. We continue to write $r,a_P$ in this gauge.

For $L>0$ set
\[
 b_{t,L}=b_t^0+A(t)\log\frac{1+e^L|z|^2}{1+|z|^2}
                +L a_0(t)-C(t),\qquad
 \psi_L=\max\{\psi,\sup_{t>a}(b_{t,L}+tr)\}^{*}.
\]
The star denotes upper regularization. The smooth part of its
slice competitor has curvature $A(t)$ times the dilated
Fubini--Study form. The lift extends as in
Section~\ref{sec:speed}. By \eqref{eq:basebound} and the linear
growth of $A,a_0$, for some $C,D>0$ independent of $L$,
\[
               \psi\le\psi_L\le\psi(r+CL)+DL .
\]
For this, bound $A+a_0$ by $Ct+D$ on $[a,\infty)$ and increase
$D$ so that $Ca+D\ge0$. The reduced energy of the dilation
term relative to $b_t^0$ is $L A(t)^2/2$ by differentiation
and the Fubini--Study mean of $|z|^2/(1+|z|^2)$, equal to $1/2$.
The bound on $\psi_L$ verifies \eqref{eq:endpoint} with constants
independent of $L$. By Lemma~\ref{lem:slope} the logarithmic mass
$F_L$ of the envelope from $\psi$ to $\psi_L$ satisfies
\begin{equation}\label{eq:lambda}
 F_{L,+}'(0)\ge\int(a_0+A/2)\,d\sigma-O(1/L).
\end{equation}

Choose $\rho>0$ so that $|z|<2\rho$ lies in the outer slice
around the test point and contains no other special point, zero
or pole of the trivialization. On $\rho<e^{L/2}|z|<2\rho$ and
$r$ in a fixed bounded outer interval,
$\psi_L$ in the $\Theta$ frame is bounded above independently
of $L$. Indeed the $L a_0$ term cancels the logarithm at $0$,
the scaled Fubini--Study term is $O(1+|t|)$, and $C(t)$ dominates
every linear function at infinity. The original $\psi$ is
bounded above there because $\Theta$ vanishes to order $k_E-1$
in the slice. The volume of this tube in $|\Theta|^2$ is comparable
to $e^{-L}$. The chord bound for the envelope and Fatou's lemma
therefore give
\[
 \limsup_{s\uparrow L}F_L(s)
 \le -\log\int_X e^{-\psi_L}\le L+C .
\]
By convexity, $F_{L,+}'(0)$ is at most
$1+(C-F_L(0))/L$. Letting $L\to\infty$ in
\eqref{eq:lambda} proves the weak inequality.

If equality held in the limiting point test, we would have
\[
 s(1-C/L)\le F_L(s)-F_L(0)\le s(1+C/L)\qquad(0<s<L)
\]
by \eqref{eq:lambda} and convexity. Write
$F_*=-\log\int_X e^{-\psi}=F_L(0)$, independently of $L$.
Then $F_L(s)\to F_*+s$ for every fixed $s>0$.
The constant family $\psi$ is a competitor. This and
\eqref{eq:stripbarrier} give
$\psi\le\Psi_s\le\mathcal T_{Cs}\psi+Ds$ on all the growing
strips. A subsequence converges in local $L^1$ and almost everywhere
to a jointly plurisubharmonic ray, by local compactness on a
countable exhaustion. Fubini's theorem and domination by
$e^{-\psi}$ give the limiting log mass $F_*+s$ for almost
every $s>0$. Convexity of the limiting weights in $s$ and the
same domination extend this identity to every $s>0$. The uniform
bound \eqref{eq:stripinitial} gives the initial value. By
Lemma~\ref{lem:rigidity} the initial derivative equals
$1+k h_\psi$ almost everywhere. This derivative is nonnegative
because the ray lies above $\psi$. Since $h_\psi$ is unbounded
above, $k\ge0$. Convexity now bounds the ray from below by
$\psi+s$ almost everywhere on $\{h_\psi>0\}$.

On the other hand, along holomorphic strips $z=e^{-\tau/2}u$
with $\rho<|u|<2\rho$ and fixed adjusted fiber coordinate in the outer
interval, both endpoint upper bounds in the $\Theta$ frame are
uniform. The change of gauge is implemented by a holomorphic
branch along the strip. More explicitly take
$U=u^{1/k_E}e^{-\tau/(2k_E)}$ and write
$w=U^{l_E}g(U)w_{\rm out}$ with $g$ a unit. Holding
$w z^{-l_E/k_E}$ fixed keeps the outer fiber coordinate in a
fixed annulus. For fixed $L$ the strip stays in a relatively
compact part of the principal chart, since $|z|\ge\rho e^{-L/2}$
and the outer radius is bounded. Thus the chord bounds the
subharmonic pullback from above on the whole strip, with a bound
that may depend on $L$. The maximum principle on the strip now
bounds it by the common boundary constant, independent of $L$.
This bound holds on open tubes and passes to the almost everywhere
limit. Take the outer interval so far out
that $h_\psi>0$ there. In that tube
$\psi=-(1-1/k_E)s+O(1)$ in the $\Theta$ frame, so the lower bound
is $s/k_E-O(1)$. The tubes have positive measure in the product
of the strip and the principal set, so this lower bound contradicts
the uniform upper bound for large $s$. This proves strict necessity
without restricting a weak derivative to an invariant divisor.
\end{proof}

\section{Uniform estimates from strict balance}\label{sec:onofri}
Assume \eqref{eq:test} throughout the remainder of the rank-one
argument. We prove sufficiency by constructing solutions on $Z_N$
and taking a limit. All constants called uniform are independent
of sufficiently large $N$. Use again the original rational $w$.
Put $v=\psi_\Theta-B$, so $e^{-\psi}$ on the principal set is a
fixed constant times $e^{-v}\eta\,dr\,d\theta$. By adding a
constant and dilating we normalize
\[
 m(t)=\int(\beta_t-B)\eta=\bar\phi_t-\sum_P a_P(t),
                \qquad m(0)=0,\quad m\le0 .
\]
Indeed this finite function is concave by the infimum formula,
and a supporting line at zero suffices. Set
\[
 P_0=\int(-m)\,d\sigma_N,\quad
 Q_0=\int Q(\phi_t)/A(t)\,d\sigma_N,\qquad
 \mathcal E_N=-P_0-Q_0/2+O(1).
\]

\begin{lemma}\label{le:onofri}
There are $\delta_0,C>0$ uniform such that
\[
                  \mathcal D_N\ge\delta_0(P_0+Q_0)-C.
\]
If $P_0+Q_0$ is bounded, then for some uniform $\epsilon>0$,
\[
 \int_{\PP^1}\int_\R e^{\epsilon|r|-(1+\epsilon)v}\,dr\,\eta
       \le C,\qquad
              \left\|\int_\R e^{-v}\,dr\right\|_{L^{1+\epsilon}(\eta)}
       \le C .
\]
\end{lemma}
\begin{proof}
On a small fixed interval about zero the densities of $\sigma_N$
are bounded below. Convexity and the minimum zero of $-m$ imply
$-m(t)\le C|t|P_0$ on a smaller interval. This follows by bounding the
values at the two ends by integration farther out and then interpolating.
Choose fixed probabilities $\nu_\pm$ with bounded densities on
short intervals just to the right and left of zero so that
$\int(-m)d\nu_\pm\le P_0/2$.
For small $\delta>0$ put $\lambda_\pm=(1-\delta)\sigma_N+\delta\nu_\pm$.
Their means have opposite signs and absolute values at least
$b_\delta>0$. On each half-line use the corresponding $\lambda$.
The Legendre inequality gives
\[
 v\ge b_\delta |r|+U+\sum_P M_P\ell_P,\quad
 U=\int\phi_t\,d\lambda,\qquad M_P=\int a_P\,d\lambda .
\]
Then $-\bar U\le(1-\delta/2)P_0+C$ and Cauchy--Schwarz gives
\[
 Q(U)\le(1+C\delta)^2\left(\int A\,d\sigma_N\right)Q_0 .
\]
This follows by applying the inequality to the gradients with
weights $A^{1/2},A^{-1/2}$, using $d\lambda/d\sigma_N\le1+C\delta$.
By strict balance one may first choose $h>1$ and then $\delta$
small, uniformly for large $N$, so that
\[
 \frac{h}{h-1}\max(0,\max_P M_P)<1,\qquad
 \frac h4(1+C\delta)^2\int A\,d\sigma_N<\tfrac12 .
\]
Indeed at the limit we require
$1/(1-\max\alpha_P)<h<2/\int A\,d\sigma$.
The first bound makes the singular factor integrable to the
conjugate exponent. Onofri's inequality on the round sphere
\cite{Onofri}, in our normalization, is
$\log\int e^{-u}\eta\le-\bar u+Q(u)/4$.
Indeed $Q(u)$ is $1/(4\pi)$ times the Dirichlet integral on
the unit round sphere, and $\eta$ is normalized round area.
Apply it to $hU$ and use H\"older's inequality. Integrating the
radial exponential yields
\[
 \log\int_X e^{-\psi}
 \le C+(1-\delta/2)P_0+
          \tfrac h4(1+C\delta)^2\left(\int A\,d\sigma_N\right)Q_0 .
\]
This proves the first assertion. Both inequalities have slack,
so the same proof with exponent $1+\epsilon$ and radial factor
$e^{\epsilon|r|}$ gives the second. The last claim follows by
H\"older in $r$.
\end{proof}

\begin{lemma}[Integrability in regular frames]\label{le:Lp}
If $P_0+Q_0$ is bounded in this normalization, then for every
fixed $p<\infty$ and compact core $K\subset X$, the densities
$e^{-\psi}$ have bounded $L^p$ norm relative to any fixed smooth
positive orbifold volume on $K$, uniformly for large $N$.
The same holds on the whole of a fixed $Z_N$ with constants
depending on $N$. For that fixed $Z_N$ the weights relative to
any smooth background are uniformly bounded above.
\end{lemma}
\begin{proof}
First fix a compactification $Z_{N_0}$ with positive anticanonical
bundle. For the assertion about a fixed quotient take $N_0=N$.
Take a basepoint-free Cartier multiple of $-K_{Z_{N_0}}$ and a
finite eigenbasis of sections. On the open set a section in the
frame $\Theta^{-m_0}$ is $p_i(z)w^{m_0t_i}$ for a rational function
$p_i$, with $a\le t_i\le N_0$. The bounds on $t_i$ follow from
the local expansion at the minimum and maximum, where all normal
weights have the corresponding signs. In fact a monomial of
multi-degree $j$ at a fixed point of weights $\lambda_k$ gives
$t_i=-\sum\lambda_k+\sum j_k\lambda_k/m_0$.
Regularity along each vertical prime in \eqref{eq:a} yields
$\ord_P p_i/m_0\ge a_P(t_i)$ in a local base frame. Consequently
\[
           m_0^{-1}\log|p_i|^2+t_i r\le L_{t_i}+C .
\]
At infinity use the transformed base differential. The maximum
of the left sides represents a weight bounded relative to a
smooth one by basepoint freeness. For $K\subset X$ pull this
fixed reference back through the interior orbifold covering.

Fix $\epsilon_1>0$ small. For each $i$ choose a nondegenerate
closed interval $I_i\subset (a,N_0)$ of regular values with
$|t-t_i|<\epsilon_1$ on $I_i$, using one side at a wall or
endpoint. For the estimate on $K$, keep $N_0$ and the intervals
fixed and take $N\ge N_0$ sufficiently large. On their union the
densities $d\sigma_N/dt$ have a common positive lower bound, since
$A>0$ there, $c_N\to c$, and the normalizing integrals converge.
For the estimate on one $Z_N$ only positivity on these intervals
is needed. Denote the ordinary average of $\phi_t$ over $I_i$ by
$U_i$. Its mean is bounded by the bound on $P_0$ and the formula
for $m$. Convexity of $Q$ and boundedness of $A$ on $I_i$ give
$Q(U_i)\le C_{I_i} Q_0$. Averaging the Legendre inequality and
using piecewise linearity gives, relative to the fixed weight
$\psi_*$,
\begin{equation}\label{eq:logbound}
 \psi-\psi_*\ge\min_i U_i(z)-C-C\epsilon_1
                   (|r|+\sum_P|\ell_P|).
\end{equation}
Onofri gives bounded $\int e^{-qU_i}\eta$ for every fixed $q$.
Here constants may depend on $\epsilon_1,q$.

For completeness let $\lambda=\eta\,dr\,d\theta$, let $\nu$ be
a fixed smooth volume in the charts in question, and put
$J=d\nu/d\lambda$ off the omitted divisors. For small $\rho>0$,
\[
 \int \exp\{\rho(|r|+\sum|\ell_P|)\}\max(1,J)^\rho\,d\nu<\infty .
\]
Indeed the logarithms and $\log^+J$ are bounded above locally
by $C+C|\log|G||$ for a nonzero holomorphic $G$, by clearing the
meromorphic coordinates and the Jacobian (use $w^N$ on $Z_N$).
Small negative powers are locally integrable by resolution or
Weierstrass preparation. To transfer the estimates for $U_i$,
write
\[
 e^{-pU_i}=
 \big(e^{-pU_i/\theta_0-|r|}/J\big)^{\theta_0}
                  e^{\theta_0 |r|} J^{\theta_0}.
\]
H\"older with exponents $1/\theta_0,1/(1-\theta_0)$, first taking
$\theta_0$ small and then $\epsilon_1$ small, proves the claim
from \eqref{eq:logbound}. The first factor is integrated using
$\lambda$. This works in the finite cyclic covering convention
as well, with a fixed multiplicity. Finally $\sup\phi_t\le
\bar\phi_t+A\le C(1+|t|)$ and the uniform upper bound for $L_t$
on the fixed compactification give the claimed upper bound by
Legendre inversion.
\end{proof}

\section{Existence on the compact approximations}\label{sec:compact}
\begin{proposition}\label{prop:compact}
If \eqref{eq:test} holds, then for all sufficiently large $N$ the
compact orbifold $Z_N$ carries a smooth shrinking soliton with
gradient $c_NV_0$ in the original circle normalization.
\end{proposition}
\begin{proof}
Fix a sufficiently
large $N$, write $c'=c_N$, take a positive invariant reference
$\psi_0$ on $Z_N$, and normalize $q=e^{-\psi_0}$ to have mass one
in the pulled-back convention. Let $\omega_0=\ddc\psi_0$ and
$\psi=\psi_0+u$. Denote by $\mu_\psi$ the probability proportional
to $e^{-c'h_\psi}\omega_\psi^2/2$. Consider
\begin{equation}\label{eq:path}
        \mu_\psi=\frac{e^{-s u}q}{\int e^{-s u}q},
                         \qquad 0\le s\le1 .
\end{equation}
All weights are invariant, with constants factored out. The
moment range $[a,N]$ is fixed. We recall the estimates for this
particular path.

At $s=0$ vary the coefficient of $h_\psi$ from zero to $c'$.
At zero coefficient the ordinary prescribed volume equation
is solved by deforming the normalized reference volume to $q$
by smooth positive invariant densities. The linearization in
both steps, modulo constants, is the complex Laplacian with
the corresponding gradient drift (zero for the volume deformation).
It is invertible by integration by parts and elliptic Fredholm
theory. The volume ratios are bounded above and below from the
fixed moment range. A uniform oscillation bound and the trace
estimate below close both deformations.

\smallskip\noindent\emph{Oscillation, trace and openness.}
The contact estimate below needs the regular-frame $L^p$ bound
of Lemma~\ref{le:Lp} with $p>2$. This is why the
$L^{1+\epsilon}$ estimate of Lemma~\ref{le:onofri}, which will
suffice on the reduced curve, was strengthened on the surface.
Take a fixed
background $\omega_0$ on a compact orbifold and suppose
$\omega_u^2/\omega_0^2$ has bounded $L^p$ norm for some $p>2$.
Normalize $\sup u=0$. Then $\int|u|\omega_0^2$ is bounded by
the Green inequality for the fixed Laplacian since
$\tr_{\omega_0}\ddc u\ge-2$ (equivalently use local
plurisubharmonic compactness on a finite covering). At a minimum
$m$ use a ball of fixed small radius in a uniformizing chart,
centered at a lift of that point, and $v=u+\epsilon|x|^2$ with
$\epsilon$ fixed small. Each linear slope in a fixed small ball
supports $v$ from below at an interior point with $u\le m+C$.
The area formula for the gradient on that contact set gives
\begin{equation}\label{eq:ABP}
 0<c_0\le\int_{\rm contact}\det_{\R}D^2v
          \le C\int_{\{u\le m+C\}}(\omega_u^2/\omega_0^2)^2\omega_0^2 .
\end{equation}
The last inequality follows by averaging the nonnegative real
Hessian with its $J$-conjugate and using $\ddc v\le\omega_u$.
H\"older and the $L^1$ bound now bound $m$ from below. The local
argument works on any fixed compact core if minima near its
boundary are already controlled.

For the trace estimate set $S=\tr_{\omega_\psi}\omega_0$ and
$\mathcal L=\tr_{\omega_\psi}\ddc-c' V_0/2$. The equation gives
\[
 \rho_\psi+c'\mathcal L_{V_0}\omega_\psi/2
                   =s\omega_\psi+(1-s)\omega_0 .
\]
In the preliminary deformations replace the right side by the
curvature of the prescribed density and $c'$ by its current
coefficient. The Chern--Lu inequality for the identity gives
\begin{equation}\label{eq:schwarz}
 \mathcal L\log S\ge-C(1+S),\qquad
 \mathcal L u=2-S-c'(h_\psi-h_0)\le C-S .
\end{equation}
Indeed the Lie derivative in the Ricci term contributes
$c'(V_0\log S-\tr_{\omega_\psi}(\mathcal L_{V_0}\omega_0)/S)/2$,
and the remaining fixed tensors are bounded relative to $\omega_0$.
The maximum of $\log S-A_0u$ for $A_0>C$ bounds $S$ given the
oscillation bound. The volume ratios then give uniform ellipticity.
Interior estimates for the fixed Laplacian first give $C^{1,\alpha}$
bounds on $u$, the equation gives a H\"older right side, and the
complex Evans--Krylov estimate~\cite{TWWY} and Schauder theory
bootstrap in the charts.

For $s<1$ the linearization of \eqref{eq:path} modulo constants
is $\mathcal L+s$ on mean-zero invariant functions with respect
to $\mu_\psi$. The first positive eigenvalue of $-\mathcal L$
is strictly greater than $s$. Indeed the integrated identity
\eqref{eq:bochner} with weight $c'h_\psi$ and curvature term
$\rho_\psi+\ddc(c'h_\psi)=s\omega_\psi+(1-s)\omega_0$ bounds the squared norm of
$\mathcal L v$ below by $s\|Pv\|^2+(1-s)\|Pv\|_{\omega_0}^2$
in the weighted measure. This proves openness.

\smallskip\noindent\emph{Closing the path and controlling the dilation.}
Along a solution branch the function
\[
 -s^{-1}\log\int e^{-su}q-\mathcal E_N(\psi)
\]
is nonincreasing. The variation in $u$ vanishes by the equation,
and the explicit derivative is $-s^{-2}$ times relative entropy
of the right side with respect to $q$. The limit at zero is
finite. By H\"older the displayed function dominates
$\mathcal D_N(\psi)$, which is consequently bounded above.
After dilation and addition of constants, Lemma~\ref{le:onofri}
bounds $P_0+Q_0$. We must still bound the dilation on this path.

Take a sequence of solutions $\psi_j=\psi_0+u_j$ with
$s_j\to s_*>0$ and $s_j<1$. Throughout this argument $N$ is
fixed. Write $T_j=a_{\exp(\ell_j/2)}$ for the normalizing
dilation, $\widetilde\psi_j=T_j^*\psi_j+d_j$ for the normalized
weight and $q_j=T_j^*q$. Set
\[
 J_j=\int (e^{-\widetilde\psi_j})^{s_j}q_j^{1-s_j},
 \qquad
 d\widetilde\mu_j=J_j^{-1}(e^{-\widetilde\psi_j})^{s_j}q_j^{1-s_j}.
\]
By change of variables and the transformation law for the energy,
\[
 J_j=e^{-s_jd_j}\int e^{-s_ju_j}q,\quad
 \widetilde\mu_j=T_j^*\mu_{\psi_j},\quad
 \mathcal E_N(\widetilde\psi_j)=\mathcal E_N(\psi_j)+d_j .
\]
Thus $-s_j^{-1}\log J_j-\mathcal E_N(\widetilde\psi_j)\le C$.
The normalized energies are bounded, so $J_j$ is bounded away
from zero. Let $\nu$ be a fixed smooth positive probability volume
on $Z_N$ in the same integration convention. H\"older's inequality
and the $L^2$ bound of Lemma~\ref{le:Lp} give, for any measurable
set $E$ and all sufficiently large $j$,
\[
 \widetilde\mu_j(E)\le
 C\left(\int_E e^{-\widetilde\psi_j}\right)^{s_j}
 \le C'\nu(E)^{s_*/4},
\]
where we used $s_j\ge s_*/2$.

Every solution with $s<1$ satisfies
\begin{equation}\label{eq:gauge}
                         \int h_0\,d\mu_\psi=0 .
\end{equation}
In fact integration of the divergence of $W_0$ against the mixed
density gives $\int(s h_\psi+(1-s)h_0)d\mu_\psi=0$, while
$\int h_\psi\,d\mu_\psi=0$ by the definition of $c_N$.
If $|\ell_j|$ were unbounded, a subsequence of $\ell_j$ would tend
to $+\infty$ or $-\infty$. Almost every orbit joins the two extrema,
so $h_0\circ T_j$ would converge $\nu$-almost everywhere to $N$
or $a$, respectively. The functions are uniformly bounded and
the preceding estimate gives uniform absolute continuity.
Consequently $\int(h_0\circ T_j)\,d\widetilde\mu_j$ would tend
to that same nonzero constant, contradicting \eqref{eq:gauge}.

Thus the dilations stay bounded. The reference densities $q_j$
are now uniformly comparable to $\nu$. Lemma~\ref{le:Lp}, the
bound on $J_j^{-1}$ and the fixed moment interval give $L^p$
bounds for the volume ratios for every fixed $p>2$, first in the
translated coordinates and then in the original ones. Apply
\eqref{eq:ABP}, followed by \eqref{eq:schwarz} and elliptic
regularity.
This closes the path up to and including one, without requiring
openness at one. The result is a smooth orbifold shrinker with
$V=c_N V_0$ and $f_N=2+c_N h_\psi$. Indeed the divergence of
$V$ in the soliton density is $-2c_N h_\psi$, giving the
normalization in \eqref{eq:sol} by taking the trace.
\end{proof}

\section{Passage to the complete shrinker}\label{sec:limit}
\begin{proposition}\label{prop:complete}
After pulling back to $X$ and dilating, the metrics of
Proposition~\ref{prop:compact} have a subsequence converging smoothly
on compact sets in orbifold charts to a complete shrinker with
gradient $cV_0$.
\end{proposition}
\begin{proof}
\emph{Uniform energy.}
For each $N$ start with the compact soliton weight in the
normalization of Lemma~\ref{lem:convex}. On the principal set
use the volume frame $\Theta_N=dz\wedge d(w^N)/(Nw^N)$, so
$p_N^*\Theta_N=\Theta$. All integrals below use the pullback to
$X$. Apply Lemma~\ref{lem:slope} with $L=1$ and
$b'_t=b_t^0-t^2$. Take the terminal weight
\[
 \psi'=\max\{\psi-M_N,\ \sup_{a<t<N}(L_t-t^2)\}^{*}.
\]
It has bounded difference from $\psi$ on each fixed $Z_N$ by
the reference estimates, so \eqref{eq:endpoint} holds.
On a fixed product box away from the marked fibers and the
zeros and poles of the trivialization, $L_t\le C(1+|t|)$
independently of $N$. The quadratic penalty bounds the second
term from above there. Choose $M_N$ large enough to obtain the
same bound for the first term. Thus $-\log\int_X e^{-\psi'}\le C$.
By the cocycle identity,
\[
  \int\frac{E_t(b'_t,\beta_t)}{A(t)}\,d\sigma_N
             =-\int t^2\,d\sigma_N-\mathcal E_N(\psi).
\]
Combining this equality with the initial slope inequality and
convexity of the logarithmic mass gives
\[
 \mathcal D_N(\psi)\le -\log\int_X e^{-\psi'}+
                               \int t^2\,d\sigma_N\le C .
\]
Here the last bound uses convergence of the second moments.
Normalize by the mean $m$ as in Section~\ref{sec:onofri}.
This preserves $\mathcal D_N$, so Lemma~\ref{le:onofri} bounds
$P_0+Q_0$. Both $\mathcal E_N$ and $\mathcal D_N$ are now bounded
on both sides. Hence $\int_X e^{-\psi}$ is bounded above and
away from zero. In this normalization the equation
on $X$ is
\begin{equation}\label{eq:exact}
    e^{-c_N h_\psi}\omega_\psi^2/2=C_N e^{-\psi},\qquad
                    0<C^{-1}\le C_N\le C ,
\end{equation}
where \eqref{eq:dh} gives
\[
 C_N=\frac{(2\pi)^2\int_a^N A(t)e^{-c_Nt}\,dt}{\int_X e^{-\psi}} .
\]
The factor from the degree of the covering is the same in both
masses. All subsequent estimates are uniform on the indicated
fixed sets as $N$ increases.

\smallskip\noindent\emph{Control along the end.}
Push \eqref{eq:exact} to the base on the principal set.
Equations \eqref{eq:dh} and Lemma~\ref{le:onofri} give
\[
 \int_a^N e^{-c_Nt}\gamma_t\,dt
    =C'_N\left(\int_\R e^{-v}dr\right)\eta,\qquad
                              0<C'_N\le C .
\]
There are no atoms at the marks on either side. Let $I$ be a
fixed closed interval of positive length strictly above the last
interior wall. For $N>\sup I$ large, the function $e^{-c_Nt}$ is
bounded below on $I$ by a positive constant independent of $N$.
Positivity thus gives a uniform $L^{1+\epsilon}(\eta)$ bound for
the density of $\int_I\gamma_t\,dt$. The mean of
$\Phi_I=|I|^{-1}\int_I\phi_t\,dt$ is bounded since
$d\sigma_N/dt$ is bounded below on $I$ and $P_0$ is bounded.
Writing $\Gamma_I=|I|^{-1}\int_I\gamma_t\,dt$, we obtain from
the Green formula
\[
 \Phi_I(z)-\overline{\Phi_I}
     =\int_{\PP^1}(\ell_P(z)+1)\,d\Gamma_I(P).
\]
The kernels $\ell_{\bullet}(z)+1$ have uniformly bounded
$L^{(1+\epsilon)/\epsilon}(\eta)$ norms by rotational invariance
and local integrability of every finite power of the logarithm.
H\"older's inequality bounds $\Phi_I$ in $C^0$.
Averaging $\psi\ge L_t+\phi_t$ and using \eqref{eq:outer} now
gives in each outer slice
\begin{equation}\label{eq:lower}
              \psi_{\rm out}\ge T r_{\rm out}-C_T
\end{equation}
for any fixed sufficiently large $T$, by taking $I$ centered
at $T$. The constant $C_T$ can depend on $T$ but is independent
of sufficiently large $N$.

Conversely, $\sup\phi_t\le\bar\phi_t+A(t)\le C(1+|t|)$ by
$m(t)\le0$. Legendre inversion and \eqref{eq:outer} give
\[
 \psi_{\rm out}\le\sup_{a\le t\le N}
                     \{t r_{\rm out}+C(1+|t|)\}.
\]
Each outer trivialization of the punctured line extends over all
finite radii, since $\pi$ is an isomorphism off the central fiber.
Choose $r_0<-C-2$. The last upper bound and \eqref{eq:lower}
bound $|\psi_{\rm out}|$ on $[r_0-1,r_0+1]$ uniformly in $N$.
The two unit secants at $r_0$ therefore bound
$h_\psi(r_0)=\partial_{r_{\rm out}}\psi_{\rm out}(r_0)$.

At a minimum of $R$ on the compact approximation the identity
$\Delta_{f_N} R=2R-2|\Ric|^2$ gives $R\ge0$. Therefore
\[
       0\le\partial_{r_{\rm out}} f_N
          =|\nabla f_N|^2/(2c_N)\le f_N/c_N .
\]
Since $c_N\ge c/2$ for large $N$, integration gives
$f_N(r)\le C\exp(2(r-r_0)_+/c)$ with $r=r_{\rm out}$.
Integrating $\partial_r\psi_{\rm out}=(f_N-2)/c_N$ bounds
$\psi_{\rm out}$ on each fixed punctured annulus. Monotonicity
along ordinary orbits and continuity across the exceptional
fiber bound $f_N$ on each compact core.

For the converse estimate take $r>r_0$. Convexity and
\eqref{eq:lower} give
\[
 h_\psi(r)\ge\frac{\psi_{\rm out}(r)-\psi_{\rm out}(r_0)}{r-r_0}
    \ge T-\frac{C_T+C+|Tr_0|}{r-r_0}.
\]
Given $B_0$, choose $T>1$ above the last wall, large enough that
$2+(c/2)(T-1)>B_0$. For all sufficiently large $N$, the right
side is at least $T-1$ once $r$ exceeds a bound independent of
$N$. Finitely many smaller outer slices cover the base. Thus
$\{f_N\le B_0\}$ lies in a single compact core for all sufficiently
large $N$.

\smallskip\noindent\emph{Local smooth convergence.}
Take a compact orbifold domain $\Omega$ with smooth boundary in
a controlled annulus and containing the exceptional fiber. Use
a fixed positive reference weight $\psi_*$ near $\overline\Omega$,
for instance the pullback of one fixed compact approximation.
Put $\omega_*=\ddc\psi_*$ and $u=\psi-\psi_*$. On $\Omega$
solve the fixed Dirichlet problem
\[
             \tr_{\omega_*}\ddc H=-2,\qquad H|_{\partial\Omega}=0 .
\]
Existence follows by the Dirichlet variational principle and
elliptic regularity in the finite charts, with ordinary boundary
regularity since the boundary is in the smooth locus. As
$\tr_{\omega_*}\ddc(u-H)=\tr_{\omega_*}\omega_\psi>0$,
the maximum principle gives
$\sup_\Omega u\le\sup_{\partial\Omega}u+\sup_\Omega H$.
The annular estimates bound the first term.
For the lower bound apply the contact argument \eqref{eq:ABP}
to a possible deep interior minimum. The right side there is at
most $C\int_{\{u\le m+C\}}e^{-2u}\omega_*^2$ by \eqref{eq:exact}
and bounded $f_N$. This is at most
$C e^{(p-2)(m+C)}\int e^{-pu}\omega_*^2$ for $p>2$, which rules
out $m\to-\infty$ by Lemma~\ref{le:Lp}.

Finally fix a compact set, choose $B_0$ with $f_N<B_0-1$ there
and use the confinement just proved. On $\{f_N<B_0\}$ use
\eqref{eq:schwarz} with the fixed local background and the operator
$\mathcal L=\Delta_{f_N}/2$. Since $|\nabla f_N|^2\le2f_N$ and
$\Delta_{f_N}f_N=4-2f_N$,
\[
                \mathcal L\log(B_0-f_N)\ge-C_{B_0}/(B_0-f_N)^2 .
\]
At a maximum of $\log S-A_0u+2\log(B_0-f_N)$ it follows that
$(B_0-f_N)^2S\le C_{B_0}$ for $A_0$ large. The bound propagates
by the oscillation estimate. This and \eqref{eq:exact} bound the
metric on both sides on the chosen compact set. The local elliptic
estimates of Section~\ref{sec:compact} give smooth subsequential
convergence on all compact subsets by a diagonal argument.

The limit solves \eqref{eq:sol} with $V=cV_0$. Its potential is
proper by the uniform containment of the sublevels (use a slightly
larger level before taking the limit). The inequality
$|\nabla f|^2\le2f$ passes to the limit, making $\sqrt{1+f}$ a
proper Lipschitz function. Thus the limit is complete.
\end{proof}

\begin{proof}[Conclusion of the rank-one classification]
Proposition~\ref{prop:necessity} proves necessity,
Proposition~\ref{prop:complete} proves sufficiency, and
Corollary~\ref{cor:one-unique} proves uniqueness.
To check that there is no additional metric identification in
class C, first transport the primitive circle by the equivariant
isomorphism of Section~\ref{sec:equivalence}. Its speed on either
side is the same by \eqref{eq:measure}, so the uniqueness
argument of Section~\ref{sec:rigidity} applies. Conversely a
biholomorphic isometry is a biholomorphism, so it preserves the
listed equivalence class. This proves C of Theorem~\ref{th:main}.
\end{proof}

\section{Toric existence and uniqueness by compact exhaustion}\label{sec:toric}

We specialize the compact approximation of~\cite[Section 3]{CHTX}
to surfaces. The choice of truncation below keeps every inward
normal primitive, including in the lattices of the compact
approximations. This allows us to work throughout with the
canonical orbifold structures.

\begin{proposition}\label{prop:toric}
Let $\Lambda$ be a lattice of rank two and let $P$ be the polygon
\eqref{eq:poly} in $\Lambda_\R^*$ with primitive inward normals
$v_0,\ldots,v_{s+1}$ as in class B. Suppose that every inequality
is irredundant. The associated
toric orbifold carries a complete torus-invariant shrinking
soliton. Among torus-invariant solutions with toric soliton field,
the normalized metric is unique up to pullback by an element of
the complexified torus.
\end{proposition}
\begin{proof}
We write $x\in\Lambda_\R$ for the logarithms of squared moduli
and $y\in\Lambda^*_\R$ for their dual variables. Use reciprocal
Lebesgue measures fixed throughout. Put $D=\operatorname{rec}(P)$
and choose a primitive $b\in\Lambda$ strictly positive on
$D\setminus\{0\}$ and parallel to none of the $v_i$. Such a
choice is possible since the interior of the dual cone is open
and the excluded directions are finite. Let $j$ tend to infinity
through positive integers relatively prime to
$\prod_{i=0}^{s+1}|\det_\Lambda(b,v_i)|$. For large $j$ set
\[
             P_j=P\cap\{\langle b,y\rangle\le j\}.
\]
The new inward normal is $-b/j$. In the lattice
$\Lambda_j=\Lambda+\Z b/j$ this vector is primitive, since $b$
extends to a basis of $\Lambda$. Each $v_i$ is also primitive in
$\Lambda_j$. Indeed, if $v_i/d\in\Lambda_j$ for an integer $d>0$,
then $jv_i/d\in\Lambda$, so $d\mid j$ by primitivity in $\Lambda$.
Taking the determinant with $b$ also gives
$d\mid\det_\Lambda(b,v_i)$, forcing $d=1$.

The polygon $P_j$ is compact and simple, and every facet function
has constant term one. It is therefore monotone with preferred
center zero. Legendre's compact existence theorem~\cite{Legendre}
gives a toric orbifold shrinker in the anticanonical normalization.
We recall how to read the boundary condition in the
fixed complex charts. With $x$ equal to the logarithms of squared
moduli, the symplectic potential (twice the potential in the
logarithms of moduli convention) at an old vertex has the form
\[
 u(y)=r_1\log r_1+r_2\log r_2+H(r),\qquad
 r_\ell=1+\langle v_\ell,y\rangle ,
\]
where we have locally renumbered the two incident normals as
$v_1,v_2$. The function $H$ is smooth, and the restrictions of $u$
to open faces have positive Hessian. In the lattice of the incident
normals the holomorphic
coordinates have $|z_\ell|^2=r_\ell\exp(1+H_{r_\ell})$.
The Jacobian in $r$ is positive up to the corner by the face
condition. The logarithmic derivative on each open edge tends to
opposite infinities at its endpoints, and minimizing $u(y)-x\cdot y$
on the compact polygon gives an interior point for every $x$.
These facts give the full complex torus and the full boundary
orbits. In a chart one uses the lattice
generated by the two incident primitive normals, dividing by the
finite lattice quotient. Off the new divisor its pullback by
the map of tori for $\Lambda\subset\Lambda_j$ is smooth on our
fixed orbifold. Indeed the map in each of the old uniformizers
is the identity before the finite group quotients. All estimates
below refer to that pullback. Its complex structure is fixed
because the fan of the old charts and their monomial transition
functions do not depend on $j$.

\smallskip\noindent\emph{The soliton vectors.}
Let $\xi_j$ minimize $V_j(\zeta)=\int_{P_j}e^{-\langle\zeta,y\rangle}dy$.
These vectors converge to the unique minimizer $\xi$ of the
analogous integral on $P$. In fact $V_j(\xi_j)\le V_j(b)\le V(b)$
and a common ball about zero forces a uniform bound on $|\xi_j|$.
Fatou's lemma at any accumulation point gives finiteness, hence
strict positivity on $D\setminus\{0\}$. For this last statement,
a ray of nonpositive pairing would give disjoint translates of
a small ball with masses bounded below. For each fixed admissible
$\zeta$, comparison to $V_j(\zeta)$ gives minimality at the limit.
Strict convexity proves convergence. The vector obtained by the
compact theorem is $\xi_j$ in our conventions. In fact on the
open torus the identity for $\det D^2\phi$ of
Section~\ref{sec:jets} and integration of $\nabla e^{-\phi}$
give the same zero barycenter equation on $P_j$. Consequently
\begin{equation}\label{eq:torproper}
                |y|\le C(1+f_j),\qquad
                f_j=2+\langle\xi_j,y\rangle,\qquad y\in P_j.
\end{equation}
Here $f_j$ is the normalized soliton potential, by the canonical
Hamiltonian formula. The estimate follows by taking limits of
$y/|y|$ if $|y|\to\infty$. The compact soliton equation gives
$|\nabla f_j|^2\le 2f_j$ by nonnegativity of the scalar curvature.

\smallskip\noindent\emph{Bounds on the closed faces.}
Let $\phi_j$ denote the convex anticanonical weight in a
logarithmic volume frame, translated and shifted to have
$\phi_j(0)=\min\phi_j=0$, and let $u_j=\phi_j^*$.
Then $u_j\ge0$, $u_j(0)=0$, and $\nabla\phi_j$ maps $\R^2$
diffeomorphically to $P_j^\circ$. The equation and its change
of variables are
\[
 \det D^2\phi_j=C_j e^{\langle\xi_j,\nabla\phi_j\rangle-\phi_j},
 \qquad
 (\nabla\phi_j)_*\frac{e^{-\phi_j}dx}{Z_j}
   =d\nu_j:=\frac{e^{-\langle\xi_j,y\rangle}dy}{V_j(\xi_j)},
 \qquad Z_j=\int e^{-\phi_j}dx .
\]
In particular $C_j=V_j(\xi_j)/Z_j$. For each fixed $j$ the gradient
is bounded and $\phi_j$ has at least linear growth, since
$0\in P_j^\circ$. Integration by parts gives
\[
 \int u_j\,d\nu_j
  =Z_j^{-1}\int(x\cdot\nabla\phi_j-\phi_j)e^{-\phi_j}dx\le2 .
\]
The densities of $\nu_j$ on a fixed ball about zero have a common
positive lower bound. Convexity and the ball mean inequality
therefore bound $u_j$ above on a smaller ball. Duality gives
$\phi_j(x)\ge\epsilon |x|-C$. Also $\phi_j(x)\le\sup_{y\in P}x\cdot y$
on a fixed ball contained in the interior of the negative dual
cone of $D$, by $u_j\ge0$. This bounds $Z_j$ and $C_j$ above
and away from zero. For every finite $p\ge1$ we obtain
\begin{equation}\label{eq:mom}
        \int |\nabla u_j|^p\,d\nu_j
          = Z_j^{-1}\int |x|^p e^{-\phi_j(x)}dx\le C_p .
\end{equation}
Fix any sufficiently large $L$ and restrict to the bounded
polygon $P_L$. The density of $\nu_j$ is bounded below there
for $j>L$. The $L^1$ bound for $u_j$, \eqref{eq:mom}, Poincar\'e
and Morrey's inequality for $p>2$ give
\begin{equation}\label{eq:facetbound}
                   0\le u_j\le C_L\quad\hbox{on }\overline{P_L}.
\end{equation}
There is no loss at vertices. Each $u_j$ is continuous there and
has at worst logarithmic gradient singularities by its compact
Guillemin boundary condition.

\smallskip\noindent\emph{Bounds in complex charts.}
The $\phi_j$ are bounded above on compact subsets of $\R^2$.
Indeed, along $x=s\xi_j$ the derivative of $f_j$ is
$|\nabla f_j|^2/2\le f_j$ and $f_j(0)=2$, while
$\partial_s\phi_j=f_j-2$. For $x$ in a fixed bounded set one
can take a single large $s$ so that $x-s\xi_j$ is in the
negative dual cone of $D$ for all large $j$. The supporting
inequality
\[
 \phi_j(x)\le\phi_j(s\xi_j)+
                \sup_{y\in P}\langle x-s\xi_j,y\rangle
\]
proves the bound, since $P$ is the sum of a compact polytope
and $D$.

At an old vertex $p$ write $x=v_i\log|z_1|^2+v_{i+1}\log|z_2|^2$
in a uniformizer. The ordinary volume frame weight is
$\psi_j=\phi_j-\langle p,x\rangle$ up to a fixed constant, since
$\langle p,v_i\rangle=\langle p,v_{i+1}\rangle=-1$. Its lower
bound follows by testing the Legendre formula at $p$ and using
\eqref{eq:facetbound}. Its derivatives with respect to the two
logarithms are $1+\langle v_k,\nabla\phi_j\rangle\ge0$, so the
upper bound on a fixed polydisk follows from the upper bound at
its distinguished corner. The bounds extend across both axes.
The forward secant from $x$ to $x+\xi_j$ bounds
$f_j-2\le\phi_j(x+\xi_j)-\phi_j(x)$ on each such compact chart,
since these translations take a fixed polydisk into a fixed
larger one. Thus $f_j$ is locally uniformly bounded as well.

\smallskip\noindent\emph{Confinement and completeness.}
On the dense orbit with $f_j\le M$ the vector $y=\nabla\phi_j(x)$
stays bounded by \eqref{eq:torproper}. Take integral generators
$d_1,d_2$ of the two boundary rays of $D$. The points $y$ and
$y+d_i$ belong to a common fixed $P_L$ when $j$ is sufficiently
large. Equation~\eqref{eq:facetbound} gives
\[
 \log|\chi^{d_i}|^2=\langle d_i,x\rangle
                 \le u_j(y+d_i)-u_j(y)\le C_L.
\]
The two characters define a finite map of the affine toric
base to $\C^2$, because their nonnegative real span is $D$.
Its composition with the modification is proper. By continuity
(use $M+1$ on the dense orbit) this proves uniform containment
of the full sublevels in compact subsets of the original
orbifold.

We now apply the localized trace argument of
Section~\ref{sec:limit} with the fields of $\xi_j$ in place of
$c_N V_0$. Their coefficients and first derivatives are bounded
on every fixed compact set. One may use a fixed pulled-back
compact approximation as background. The differences of the
anticanonical weights are locally bounded by the chart estimates,
and the volume ratios are bounded on both sides by the equation
and the bounds on $C_j,f_j$. The maximum of
$\log\tr_{\omega_j}\omega_*-A(\psi_j-\psi_*)+
2\log(M-f_j)$ on $\{f_j<M\}$ gives the uniform trace bound on
$\{f_j\le M-1\}$, as before. Local elliptic regularity and
exhaustion give a smooth limit. Its potential is proper by
confinement and satisfies $|\nabla f|^2\le2f$, proving completeness.

Finally any toric solution with toric soliton field has the same
moment polygon by the open orbit argument in
Section~\ref{sec:jets}. Its soliton direction is the unique minimizing
vector $\xi$. After fixing the constant in the equation its
logarithmic weight has moment measure $e^{-\langle\xi,y\rangle}
\mathbf1_P\,dy$. The logarithmic weight is finite and smooth on all of $\R^2$, hence
essentially continuous. The moment measure uniqueness theorem
of Cordero-Erausquin and Klartag~\cite[Theorem 2]{CEK} applies
since the measure is finite, full dimensional and centered. Thus
the weights differ by a translation $x\mapsto x+\lambda$ in
logarithmic coordinates. Since $x_i=\log|z_i|^2$, this translation
is induced by the positive real point with coordinates
$e^{\lambda_i/2}$ in the complexified torus. It extends to the
toric orbifold, and equality of the metrics on the dense orbit
extends by smoothness in the uniformizing charts.
\end{proof}

This completes the proof of Theorem~\ref{th:main}. At a vertex
the index of the sublattice spanned by the adjacent primitive
normals equals the order of the local group. The singular points
correspond precisely to the vertices of index greater than one.

\section{Evaluating the balance condition}\label{sec:tests}
All integrations in \eqref{eq:measure} use finitely many
polynomial--exponential integrals and a unique positive root.
Writing $\beta_{Pi}=1-1/k_{Pi}$, one has
\[
 u_P(t)=\beta_{P0}-d_{P0}t+
       \sum_{i=1}^{r_P}(d_{Pi}-d_{P,i-1})(t_{Pi}-t)_+ .
\]
Here $x_+=\max(x,0)$. The formula follows by matching the last
affine piece and the slope jumps. In particular, with
$R(s)=\int(s-t)_+\,d\sigma(t)$ one can use
\[
 \alpha_P=\beta_{P0}+
        \sum_{i=1}^{r_P}(d_{Pi}-d_{P,i-1})R(t_{Pi}).
\]
Only the discrete data enter these expressions. The positions of
the points still enter the isomorphism test.
\subsection{The role of nonintegral slopes}
Let $K_P=\max_i k_{Pi}$, $T=\{P:K_P>1\}$ and $r=|T|$. Then
\[
             B_0=A(0)=2-\sum_{P\in T}(1-1/K_P)>0 .
\]
Thus $r\le3$, and at $r=3$ the three maxima form a spherical
triple. At $P\in S\setminus T$ every break time is zero.
By strict ordering there is just one added ray. Its normalized
list is $(0,h_P)$ for an integer $h_P\ge1$. Put
\[
 H=\sum_{P\in S\setminus T}h_P,\qquad
 M=\int (-t)_+\,d\sigma=\int t_+\,d\sigma>0 .
\]
Then $\alpha_P=h_PM$ at such a point. At $P\in T$ Jensen gives
$\alpha_P\ge u_P(0)=1-1/K_P\ge1/2$. Also
$\sum\alpha_P=2-\int A\,d\sigma<2$.

\begin{proposition}\label{prop:table}
For the models in class C the balance condition
\eqref{eq:test} has the following equivalent forms.
\[
\begin{array}{c|l}
 r & \text{Condition}\\ \hline
 0 & 2\max h_P<H\\
 1 & \text{never satisfied}\\
 2 & |\alpha_{P_1}-\alpha_{P_2}|< H M,\quad T=\{P_1,P_2\}\\
 3 & \text{always satisfied}
\end{array}
\]
\end{proposition}
\begin{proof}
For $r=0$ cancel $M$. For $r=3$ every special point has weight
less than one since the other two sum to at least one. Each
ordinary weight is less than $1/2$ since the total is less than
two. Thus all strict inequalities hold. For $r=2$ each ordinary
weight is less than one and the two special weights sum to at
least one. Testing just the two special points gives the formula.

For $r=1$ we prove the bound
\begin{equation}\label{eq:bound}
        M<\frac{B_0}{3u-v},\qquad u=A'(0-),\quad v=A'(0+).
\end{equation}
Here $u\ge v+H$ and $v\ge\deg D_0>0$. Let $M_-(s)$ be the mean
of $x$ for the probability proportional to $A(-x)e^{sx}$ on
$[0,-a]$, and $M_+(s)$ the mean for $A(x)e^{-sx}$ on $[0,\infty)$
for $s>0$. By zero mean,
$1/M=1/M_-(c)+1/M_+(c)$. By concavity $A(-x)/(B_0-ux)$ decreases
until $-a$, and $-a\le B_0/u$. Extend the numerator by zero up
to $B_0/u$. Comparison with the triangular density gives
$M_-(0)\le B_0/(3u)$. Similarly $A(x)/(B_0+vx)$ decreases, whence
\[
 M_+(c)\le\frac{B_0c+2v}{c(B_0c+v)},\qquad
 \frac1{M_+(c)}>c-\frac{v}{B_0}.
\]
These comparisons follow by integrating the increasing function
$x$ against a decreasing density ratio, whose covariance with
$x$ is nonpositive. Monotonicity of the ratios follows by
differentiating on the affine pieces. For a concave numerator
$f$ and its tangent $g$ at zero, $f'g-fg'$ starts at zero and
is nonincreasing wherever $g>0$.

For the negative side the tilted density is log concave.
Any nonnegative random variable with a log concave density
has variance at most the square of its mean. In fact its survival
function $S$ satisfies $S(x+y)\le S(x)S(y)$ because the conditional
density of the excess over $x$ has decreasing ratio to the original
density by log concavity. Double integration gives
$\mathbb E[X^2]/2\le(\mathbb E X)^2$. Consequently
$M_-'(s)=\operatorname{Var}_s(x)\le M_-(s)^2$ and
$1/M_-(c)\ge3u/B_0-c$, proving \eqref{eq:bound}.
When $r=1$, $B_0\le3/2$ and $3u-v\ge3H+2v$. Hence
$HM<B_0/3\le1/2$ whereas the single special weight is at least
$1/2$. This excludes strict balance.
\end{proof}

\section{Three directions and a non-toric shrinker}\label{sec:three}

We prove Theorem~\ref{th:examples}(i). Choose any three distinct
lines through the origin. Their projective classes can be taken to
be $0,1,\infty$ by a linear change of coordinates. In these
coordinates the example has the equation
\[
          X_*=\Bl_{(xy(x-y),\,(x,y)^4)}\C^2 ,
\]
as will also follow from Proposition~\ref{prop:ideal} below.
We first use the point blowups to exhibit the local group and
the obstruction to a second circle.

\subsection{Local charts and the automorphism rank}
Use coordinates $Z=(x,y)$ and write $z=y/x$, $w=x$. For the local calculations make a further linear change so that
the three points $z_i$ are finite. Blow up the origin, and then
these three points on the exceptional line. The strict transform of the original exceptional line has square $-4$. In a neighborhood of it the fiber coordinate is $d=w/P(z)$, where
$P(z)=\prod_i(z-z_i)$.
Indeed each blowup divides the old fiber coordinate by one local equation of the center on the base. This chart together with its counterpart at infinity is the total space of $\mathcal O_{\PP^1}(-4)$ near the zero section. Its contraction is the fourth Veronese cone, with uniformizing coordinates
\[
        z=v/u,\qquad d=u^4,\qquad
        (x,y)=(u,v)P_3(u,v),\qquad P_3(u,v)=u^3P(v/u).
\]
The group $\mu_4$ acts by scalars. At the other end of each new exceptional curve the smooth coordinates are $(w,q)$, with $z=z_i+wq$. The scalar action on the plane has weights $(1,-1)$ there and lifts with infinitesimal weights $(1/4,1/4)$ in the central chart.

The three remaining curves $E_i$ are all the compact irreducible curves, since any such curve maps to a point of the plane. They meet at the quotient point. A connected compact torus preserves each of them. It descends to the plane since the proper modification satisfies $\pi_*\mathcal O_X=\mathcal O_{\C^2}$. Its derivative at the origin preserves each of the three tangent lines. Indeed along a generic point of $E_i$ the expression $y=z_iw+w^2q$ identifies the limiting direction of $\pi$ with $[1:z_i]$. Hence every derivative is scalar. The derivative representation of an effective compact torus is faithful by local holomorphic linearization (average the coordinates against the inverse derivative), analytic continuation, and the isomorphism off the exceptional set. Its rank is at most one.

\subsection{The balance calculation}
The scalar action has $b=1$, three lists $(0,1)$ and
$D_0=[\infty]$, $D_+=D_0+\sum_i[z_i]$. Indeed the valuation pairs
of $(z-z_i,w)$ are $(1,0)$ on the original fiber and $(1,1)$
on $E_i$. Each break is at $t=0$. Hence
\[
 a=-\tfrac12,\qquad -K_{X_*}\cdot E_i=\tfrac12,\qquad
 u_{z_i}(t)=(-t)_+,\qquad
 A(t)=
 \begin{cases}2+4t&-\tfrac12\le t\le0,\\
               2+t&t\ge0 .
 \end{cases}
\]
The three weights are equal and positive, so \eqref{eq:test}
is strict. Theorem~\ref{th:main} gives existence and uniqueness.
It determines the vector field as well. For $c>0$,
\[
 Z(c)=\int_{-1/2}^\infty A(t)e^{-ct}\,dt
      =\frac{4e^{c/2}-3}{c^2},\qquad
 Z'(c)=0\ \Longleftrightarrow\ (4-c)e^{c/2}=3 .
\]
The unique positive solution lies in $(3,4)$ by the endpoint
signs and strict convexity of $Z$. In particular, on the end
$\nabla^{1,0}f=c(x\partial_x+y\partial_y)$ and the convergence
in \eqref{eq:ac} uses $\delta_L Z=L^c Z$. By Theorem~\ref{th:ac} the cone has
link diffeomorphic to $S^3$, positive scalar curvature away
from its vertex and normal analytic completion $\C^2$. This proves part (i).

\subsection{Higher multiplicities and moduli}
The construction extends to integral lists $(0,h_i)$. To realize
them over the plane, blow up the origin and then make $h_i$ point
blowups in direction $i$. After the first blowup in that direction
always use the intersection of the latest curve with the strict
transform of the original exceptional line. The successive
new rays are $(1,1),\ldots,(1,h_i)$ by addition of adjacent
primitive vectors. Keep only the last one on each arm and contract
the central curve. This contracts a curve of square $-(1+H)$
and, for each $h_i>1$, a disjoint chain of $h_i-1$ curves of
square $-2$. Section~\ref{sec:construction} constructs these
contractions algebraically. Each surviving curve has anticanonical
degree $2/(1+H)$, and the singularities have types
$\frac1{1+H}(1,1)$ and $A_{h_i-1}$ for $h_i>1$.

\begin{proposition}\label{prop:ideal}
For the case $r=0$ of Proposition~\ref{prop:table}, $b=\deg D_0$ is a positive integer and the
end is the scalar quotient $\C^2/\mu_b$. Choose $Q=\infty$
and $P_i=[1:z_i]$. Write
\[
 F(x,y)=\prod_i(y-z_i x)^{h_i},\quad H=\sum_i h_i,\qquad
 R_b=\C[x,y]^{\mu_b},\quad \mathfrak m_b=(R_b)_{>0}.
\]
The model has the concrete form
\begin{equation}\label{eq:bl}
 X=\operatorname{Norm}\!\left(
    \Bl_{(F^b,\,\mathfrak m_b^{H+b})}\Spec R_b\right).
\end{equation}
Here $\operatorname{Norm}$ denotes normalization. For $b=1$ the
ordinary blowup is already normal, giving
\begin{equation}\label{eq:simple}
                 X=\Bl_{(F,(x,y)^{H+1})}\C^2 .
\end{equation}

\end{proposition}
\begin{proof}
The ideal in \eqref{eq:bl} is generated by $F^b$ and all monomials
of degree $b(H+b)$. On the $x^{b(H+b)}$-chart set $z=y/x$,
$w=x^b$. The ratios give $z$ and $s^b$ with
$s=F(1,z)/w$ in the fraction field. The normalization is
\[
                           ws=F(1,z).
\]
Indeed $s$ is integral, the resulting ring is birational and
the displayed hypersurface is normal by the isolated singularity
criterion. This is precisely the chart with rays $(1,0),(1,h_i)$
near $z_i$, and gives an $A_{h_i-1}$ point if $h_i>1$.
There is a corresponding $y$-chart.

On the $F^b$-chart write the degree-$b$ base monomials as
$F(u,v)u^jv^{b-j}$. Then the other generators, the ratios of
degree-$b(H+b)$ monomials to $F^b$, are all degree-$b(H+b)$
monomials in $u,v$. The integral closure is
$\C[u,v]^{\mu_{H+b}}$. Indeed this ring is normal and finite over this chart
since the latter contains its $b$-th Veronese, and their fields
are both generated by $z=v/u$ and $u^{H+b}=w/F(1,z)$.
The three charts cover by the Veronese relations. The overlap
identification and the vertical orders show this is the constructed
surface with central point $\frac1{H+b}(1,1)$. If $b=1$ no chart
needed normalization.
\end{proof}

Applying Proposition~\ref{prop:table} with $r=0$ and taking $b=1$
now proves \eqref{eq:preview}. In particular, relative ampleness
alone fails to imply existence even for three directions. The
example with heights $(2,1,1)$ satisfies all the degree and
singularity conditions and fails strict balance by equality.

\begin{example}[A genuine holomorphic parameter]
For $\lambda\in\C\setminus\{0,1\}$ let
\[
 M_\lambda=\Bl_{\left(xy(x-y)(x-\lambda y),\,(x,y)^5\right)}\C^2 .
\]
The four directions all have height one. These satisfy
\eqref{eq:test} since $2<4$. The unique singular point is
$\frac15(1,1)$, and each surface has the same configuration of
four compact curves. Nevertheless
\[
 M_\lambda\simeq M_\mu
 \quad\Longleftrightarrow\quad
 \mu\in\left\{\lambda,\frac1\lambda,1-\lambda,\frac1{1-\lambda},
           \frac{\lambda}{\lambda-1},\frac{\lambda-1}{\lambda}\right\}.
\]
Indeed the derivative at the vertex of any descended biholomorphism
permutes the four tangent directions. Conversely a linear change
carrying these four directions to the other four identifies the
ideals. The six values form the cross-ratio orbit, with possible
coincidences. For example $M_2$ and $M_3$ are not biholomorphic.
\end{example}

\section{Toric shrinkers on weighted blowups}\label{sec:weighted}
For an integer $n\geq 1$, consider the toric surface
\[
 X_n=\Bl_{(x^n,y)}\C^2
   =\{((x,y),[S:T])\in\C^2\times\PP^1 : yS=x^nT\}.
\]
We give it its effective canonical orbifold structure. The chart $S\ne0$ has coordinates $(x,u)$, where $u=T/S$ and $y=x^nu$. The chart $T\ne0$ has equation $yt=x^n$, where $t=S/T$. Its uniformizing map is
\[
 (a,b)\longmapsto (x,y,t)=(ab,a^n,b^n),\qquad
 (a,b)\sim(\zeta a,\zeta^{-1}b),\quad \zeta^n=1 .
\]
Thus for $n>1$ the only orbifold point is the $A_{n-1}$ point on the exceptional curve $E\simeq\PP^1$.

The fan is obtained by adding $(1,n)$ to the first quadrant.
The two determinants at this ray are $n$ and $1$, and
\eqref{eq:tor} reads $1<n+1$. Thus $-K_{X_n}\cdot E=1$ and the
classification already gives a unique shrinker up to biholomorphism.
For $n>1$ the singularity prevents $X_n$ from being smooth,
despite the torus action and the plane end. This proves the
existence assertion of Theorem~\ref{th:examples}(ii).
We next give the metric itself and identify its cone.

\subsection{The parameters for \texorpdfstring{$n\ge2$}{n at least two}}
We reserve $c$ and $A$ in this section for two constants in
orthotoric coordinates, unrelated to the rank-one speed and area
function of \eqref{eq:measure}. Fix $n\ge2$.
For $c\geq2$, let $A=A(c)>0$ be the positive root of
\begin{equation}\label{root}
 (c-1)A^2-(n-1)A-\frac{2n}{c}=0.
\end{equation}
Define
\[
 h_c(z)=(n+1)z-1-\frac{n}{c}z^2,\qquad
 I(c)=\int_0^1 e^{-A(c)z}h_c(z)\,\dd z .
\]
\begin{lemma}\label{lem:param}
There is exactly one $c>2$ with $I(c)=0$.
\end{lemma}
\begin{proof}
At $c=2$ we have $A=n$ and
$2e^{-nz}h_2(z)=(e^{-nz}z(z-2))'$, so $I(2)=-e^{-n}/2$.
As $c\to\infty$, \eqref{root} gives $A(c)\to0$ and $I(c)\to(n-1)/2>0$.

For uniqueness, let $\mathbb E_c$ denote expectation on $[0,1]$ for the probability density proportional to $e^{-A(c)z}$. Implicit differentiation of \eqref{root} gives $A'(c)<0$. Then
\[
 \frac{\dd}{\dd c}\mathbb E_c[h_c]
  =\mathbb E_c[nz^2/c^2]-A'(c)\operatorname{Cov}_c(z,h_c)>0 .
\]
Indeed $h_c'(z)\geq1$ on $[0,1]$, so the covariance is positive by averaging
$(z-w)(h_c(z)-h_c(w))/2$ over two independent samples. This proves the assertion.
\end{proof}

\subsection{An orthotoric metric on the open orbit}
Fix the zero of $I$ in Lemma \ref{lem:param}. Put $\lambda=n/[c(c-1)]$, $Q=2h_c/(c-1)$, and set
\begin{equation}\label{profiles}
 F(z)=2(z-c)+\frac{2\lambda}{A}(z-c)^2,\qquad
 B(z)=F(0)e^{Az}-F(z).
\end{equation}
Substitution of \eqref{root} gives
\[
 F'-AF=Q,\qquad B'-AB=-Q,\qquad
 B(z)=-e^{Az}\int_0^z e^{-As}Q(s)\,\dd s .
\]
In particular $B(0)=B(1)=0$. Since $Q$ is strictly increasing on $[0,1]$ and changes sign there, its weighted integral from $0$ to $z$ is negative for $0<z<1$. Thus $B>0$ on $(0,1)$, and clearly $F>0$ on $(c,\infty)$. The boundary slopes are
\begin{equation}\label{slopes}
 F(c)=0,\qquad F'(c)=2,\qquad B'(0)=\frac{2}{c-1},\qquad B'(1)=-\frac{2n}{c}.
\end{equation}

\subsubsection*{The metric and its complex structure}
Use $\xi>c$, $0<\eta<1$ and angles $\theta=(\theta_1,\theta_2)$ in $\R^2/(2\pi\Lambda)$, where
\[
 \Lambda=\Z\nu_0+\Z\nu_1,\quad
 \nu_0=(0,c-1),\quad \nu_1=(c/n,-c/n),\quad \nu_c=\nu_0+n\nu_1=(c,-1).
\]
Write $p=\xi+\eta$, $q=\xi\eta$, $D=\xi-\eta$, $\alpha=\dd\theta_1+\eta\,\dd\theta_2$ and
$\gamma=\dd\theta_1+\xi\,\dd\theta_2$. Hereafter $F$ and $B$ without arguments stand for $F(\xi)$ and $B(\eta)$. Define
\begin{equation}\label{metric}
 \boxed{\quad g=D\left(\frac{\dd\xi^2}{F}+\frac{\dd\eta^2}{B}\right)
      +\frac{F\alpha^2+B\gamma^2}{D},\qquad f=Ap .\quad}
\end{equation}
Set $\om=\dd p\wedge\dd\theta_1+\dd q\wedge\dd\theta_2=\dd\xi\wedge\alpha+\dd\eta\wedge\gamma$.
On the open rectangle define logarithmic coordinates by the exact differentials
\begin{equation}\label{logs}
 \dd Y_1=\frac{\xi\,\dd\xi}{F}-\frac{\eta\,\dd\eta}{B},
 \qquad
 \dd Y_2=-\frac{\dd\xi}{F}+\frac{\dd\eta}{B}.
\end{equation}
Writing $m=(p,q)^t$, we have $\dd Y=G\,\dd m$, where
\[
 G=\frac{1}{D}\left[
 \frac1F\binom{\xi}{-1}(\xi,-1)+
 \frac1B\binom{-\eta}{1}(-\eta,1)\right],\qquad \det G=\frac1{FB}.
\]
Direct expansion gives $g=\dd m^tG\,\dd m+\dd\theta^t G^{-1}\dd\theta$. Hence $Y+\ii\theta$ are local holomorphic coordinates in which $g$ is K\"ahler with form $\om$. Also $\nabla f=A\partial_{Y_1}$ is real holomorphic.

\subsubsection*{The soliton equation}
Use $\dc h=-\dd h\circ J$, so $\dd\dc=2\ii\partial\bar\partial$. The Hermitian determinant in the coordinates $Y+\ii\theta$ is a constant multiple of $FB$. Since $\dc\xi=F\alpha/D$ and $\dc\eta=B\gamma/D$,
\begin{align*}
 \dc(\log(FB)-f)
  &=\frac{Q(\xi)\alpha-Q(\eta)\gamma}{D}\\
  &=\left(\frac{2(n+1)}{c-1}-2\lambda p\right)\dd\theta_1
    +\left(\frac{2}{c-1}-2\lambda q\right)\dd\theta_2 .
\end{align*}
Taking $-\tfrac12\dd$ gives $\rho_g+\tfrac12\dd\dc f=\lambda\om$. Since $\nabla f$ is real holomorphic, the Hessian is $J$-invariant, so this is precisely $\Ric(g)+\nabla^2 f=\lambda g$.

\subsection{The complex surface and its boundary charts}
The specified angular lattice is essential. We now verify that the logarithmic coordinates in \eqref{logs} cover the full open orbit of $X_n$ and extend in the prescribed uniformizers.

\subsubsection*{The moment region}
In the $(p,q)$-plane consider the affine functions
\begin{align*}
 \ell_0&=(c-1)q=(c-1)\xi\eta,\\
 \ell_1&=(c/n)(p-q-1)=(c/n)(\xi-1)(1-\eta),\\
 \ell_c&=cp-q-c^2=(\xi-c)(c-\eta).
\end{align*}
Their inward normals are $\nu_0,\nu_1,\nu_c$. The closed strip $\xi\geq c$, $0\leq\eta\leq1$ maps diffeomorphically, as a manifold with corners, onto $P=\{\ell_0,\ell_1,\ell_c\geq0\}$. Indeed, the polynomial $z^2-pz+q$ has signs $\geq0,\leq0,\leq0$ at $0,1,c$, respectively. Its two roots belong to $[0,1]$ and $[c,\infty)$, and are separated by at least $c-1$. The identity
\[
 \ell_0+n\ell_1=\ell_c+c(c-1)
\]
exhibits $P$ as a quadrant cut by a single line. In the basis $\nu_0,\nu_1$ the three rays are exactly $(1,0),(0,1),(1,n)$. The compact edge $\ell_c=0$ corresponds to $E$.

\subsubsection*{The full dense torus}
Write $\theta=\nu_0\phi_0+\nu_1\phi_1$, where each $\phi_i$ has period $2\pi$. The characters corresponding to the dual basis are
\begin{equation}\label{xy}
 x=\exp\left(\frac{Y_1+Y_2}{c-1}+\ii\phi_0\right),
 \qquad y=\exp\left(\frac{n}{c}Y_1+\ii\phi_1\right).
\end{equation}
The map $Y\colon P^\circ\to\R^2$ is injective since $\partial Y/\partial m=G>0$ on a convex domain. It is also proper. To see this, \eqref{slopes} and \eqref{logs} first give
\begin{equation}\label{residue}
 Y-\tfrac12\big(\nu_0\log\ell_0+\nu_1\log\ell_1+\nu_c\log\ell_c\big)
 \quad\text{smooth up to every finite boundary point.}
\end{equation}
For instance, at $\eta=0$ the residue in $\dd Y$ is $(0,c-1)/2$. At $\eta=1$ and $\xi=c$ it is $\nu_1/2$ and $\nu_c/2$, respectively. The other factors in each $\ell_j$ are smooth and positive. Since the incident normals at any vertex are independent, $Y$ escapes every compact set at finite boundary points.

If $\xi\to\infty$ and $Y_2$ stays bounded, convergence of $\int^\infty\dd\xi/F$ forces $\eta$ to stay away from $0,1$ by \eqref{logs}. But $\int^\infty \xi\,\dd\xi/F=\infty$, so $Y_1\to\infty$. This proves properness. The image of this local diffeomorphism is open and closed in $\R^2$, hence is all of $\R^2$. Formula \eqref{xy} therefore gives a biholomorphism with $(\C^*)^2$.

\subsubsection*{The three one-dimensional orbits}
Restricting \eqref{logs} to each edge after cancellation gives the following derivatives.
\[
\begin{array}{c|c|c}
 \text{edge}&\text{character}&\text{tangential derivative of its log modulus}\\ \hline
 \eta=0& y & n\xi/(c F)\\[2pt]
 \eta=1& x &(\xi-1)/((c-1)F)\\[2pt]
 \xi=c& t=x^n/y & n(c-\eta)/(c(c-1)B)
\end{array}
\]
The variable is $\xi$ on the first two edges and $\eta$ on the last. Each derivative is positive with divergent integrals at both ends. All three log moduli thus have range $\R$. Each character is primitive on its remaining circle, so all three orbits are covered once.

\subsection{Orbifold regularity and completeness}
\subsubsection*{The two uniformizers}
Fix the vertex where $\ell_c=\ell_j=0$, with $j=0$ or $1$. On the region where the third facet function is positive put
\[
 V=(\nu_c\ \nu_j),\qquad r=\binom{\ell_c}{\ell_j},\qquad
 \varphi=V^{-1}\theta,\qquad L=V^{-1}Y .
\]
Work on the cover on which the two entries of $\varphi$ have period $2\pi$. Define $w_i=\exp(L_i+\ii\varphi_i)$ for $i=1,2$. The following identities come directly from \eqref{xy}.
\[
\begin{array}{c|c|c|c}
 j & (w_1,w_2) & (x,y) & \text{covering group}\\ \hline
 0 & (a,b) & (ab,a^n) & \mu_n\\[2pt]
 1 & (x,u) & (x,x^nu) & \{1\}
\end{array}
\]
For $j=0$ the lattice quotient is generated by $\nu_1=(\nu_c-\nu_0)/n$, which acts by
$(a,b)\mapsto(\zeta a,\zeta^{-1}b)$ for $\zeta=e^{2\pi\ii/n}$. Thus $t=b^n$. For $j=1$ the columns of $V$ form a lattice basis. These are precisely the two charts at the start of this section, with $t=1/u$ on their overlap.

\begin{lemma}\label{lem:reg}
The form $\om$ and the function $f$ extend smoothly on both uniformizers. The extension of $\om$ is K\"ahler.
\end{lemma}
\begin{proof}
By \eqref{residue}, $L_i=\tfrac12\log r_i+H_i(r)$ with $H_i$ smooth wherever the third facet function is positive. Hence $s_i=|w_i|^2=r_i e^{2H_i(r)}$. These relations have a smooth local inverse up to the axes. In fact $\dd r=V^t\dd m$ gives
\[
 \frac{\partial L}{\partial r}=V^{-1}G V^{-t},\qquad
 \det\frac{\partial s}{\partial r}
 =\frac{4s_1s_2}{(\det V)^2 F B}.
\]
The last expression extends smoothly and is strictly positive. Each vanishing factor of $FB$ is simple by \eqref{slopes}, and the corresponding $r_i$ vanishes to the same order. The inverse function theorem applies at the edges and the vertex. The preceding orbit calculations ensure that every point of the chart is reached, including both axes.

We may therefore write $r_i=s_i k_i(s)$ with $k_i=e^{-2H_i(r(s))}>0$ smooth. We have
\[
 \om=\sum_i\dd r_i\wedge\dd\varphi_i
 =\sum_i\left(k_i\,\dd s_i\wedge\dd\varphi_i+
                   \dd k_i\wedge s_i\,\dd\varphi_i\right).
\]
Both $s_i\,\dd\varphi_i=\operatorname{Im}(\bar w_i\,\dd w_i)$ and its differential are smooth. The top exterior power is nonzero, since it is a nonzero constant times $\det(\partial r/\partial s)$ times Euclidean volume. The extended real $(1,1)$-form is thus positive by continuity. Finally $f=Ap$ is smooth since $m$ is affine in $r$. All extensions are invariant under the covering groups.
\end{proof}

\subsubsection*{Completeness}
On the charts, the soliton equation and holomorphicity of the gradient extend by continuity. The function $\xi$ is proper since each closed finite strip is compact after including the collapsing circles. More explicitly, for any sequence in such a strip take a subsequence with limiting moments, choose a vertex chart with third facet function positive at the limit, and use boundedness of $s_i$ to obtain a convergent lift. By \eqref{metric},
\[
 g\ \geq\ \frac{\xi-1}{F(\xi)}\,\dd\xi^2,\qquad
 \int_{c+1}^{\infty}\sqrt{\frac{z-1}{F(z)}}\,\dd z=\infty .
\]
The inequality extends to the axes for $\xi>c$. Hence every
escaping path has infinite length.

\subsubsection*{Normalization and the soliton weights}
The normalized pair in \eqref{eq:sol} is
\begin{equation}\label{eq:norm-ortho}
             g_n=\lambda g,\qquad
             f_n=Ap+2-\frac{Ac(n+1)}{n}.
\end{equation}
Indeed, rescaling the metric by $\lambda$ gives the first equation.
For the second, the volume density in the four coordinates is $D$,
and
\[
 \Delta_g(Ap)=A\frac{F'(\xi)+B'(\eta)}D,\qquad
 |\nabla(Ap)|_g^2=A^2\frac{F(\xi)+B(\eta)}D .
\]
By the trace of the soliton equation and \eqref{profiles},
\[
 \Scal_g+|\nabla(Ap)|_g^2
 =A^2\frac{F(\xi)-F(\eta)}D=2\lambda Ap+2A^2-4A\lambda c .
\]
Now use $A^2/\lambda-2Ac=2-Ac(n+1)/n$ from \eqref{root}.
By \eqref{xy}, $V=(A/\lambda)\partial_{Y_1}$ gives
\begin{equation}\label{eq:tworates}
 \nabla^{1,0}_{g_n}f_n=b_1 x\partial_x+b_2 y\partial_y,\qquad
 b_1=\frac{Ac}{n},\qquad b_2=A(c-1).
\end{equation}
These are precisely the two rates of Theorem~\ref{th:ac}. They
are distinct since $n\ge2$ and $c>2$.

\subsection{The metric on the link}
We record the end geometry for the unscaled metric. Put $\tau=\lambda/A$, $\xi=\tau R^2/2$, and $\beta=\dd\theta_2$. On the link define
\[
 h=\frac{\dd\eta^2}{B}+B\beta^2,\qquad
 g_C=\dd R^2+R^2\left(\tau^2\alpha^2+\frac{\tau}{2}h\right),
 \qquad \om_C=\frac{\tau}{2}\dd(R^2\alpha).
\]
The link is $S^3$. Indeed, in the angular basis $\nu_0,\nu_1$ the two end circles collapse as in
$(\sqrt\eta\,e^{\ii\phi_0},\sqrt{1-\eta}\,e^{\ii\phi_1})$. The tensors $h,\alpha,B\beta$ are smooth there. To check this at either endpoint, take $s=\eta$ or $1-\eta$, let $\phi$ denote the collapsing angle and put $k=c-1$ or $c/n$, respectively. Then $B=2s/k+O(s^2)$ and $\beta=\pm k\,\dd\phi$ plus a smooth form along the surviving circle. The polar part of $h$ is
$k(\dd s^2/(2s)+2s\,\dd\phi^2)$, Euclidean up to scale in $\sqrt{2s}\,e^{\ii\phi}$. All residual terms are smooth combinations of $\dd s$, $s\,\dd\phi$ and the surviving angular form. The coefficient of $\dd\phi$ in $\alpha$ is $O(s)$, and $\alpha$ is nonzero on the surviving circle.

Expanding $\gamma=\alpha+D\beta$ in \eqref{metric} gives
\[
 g=\frac{D}{F}\dd\xi^2+D h+\frac{F+B}{D}\alpha^2+2B\alpha\beta,\qquad
 \om=\dd\xi\wedge\alpha+\dd\eta\wedge\alpha+D\,\dd\eta\wedge\beta,
\]
where products in the metric are symmetric. As $F=2\tau\xi^2+O(\xi)$, the rescaled tensors $L^{-2}D_L^*(g,\om)$, $D_L(R,\cdot)=(LR,\cdot)$, converge smoothly on compact annuli to $(g_C,\om_C)$ with error $O(L^{-2})$. Indeed, the displayed coefficients after rescaling are smooth in $L^{-2}$ down to zero. The limit is K\"ahler since the parallel compatible complex structures also converge.

To see that $g_C$ is nonflat, take the real trace of the soliton equation. The volume density in $(\xi,\eta,\theta_1,\theta_2)$ is $D$, so
\[
 \Scal_g=4\lambda-\frac{A(F'(\xi)+B'(\eta))}{D}
 =-\frac{A^2 F(0)e^{A\eta}}{D}.
\]
As $c>2$, equation \eqref{root} yields
\[
 2A(c-1)=n-1+\sqrt{(n-1)^2+8n(1-1/c)}>2n,\qquad
 F(0)=2c\left(\frac{n}{A(c-1)}-1\right)<0.
\]
Consequently $R^2\Scal_g\to -2A^2 F(0)e^{A\eta}/\tau>0$. Constant rescaling preserves nonflatness.

To identify this expression with the cone in the holomorphic
coordinates of Theorem~\ref{th:ac}, denote the map in \eqref{xy}
by $\mathcal X$. The $\xi$-terms in \eqref{logs} integrate at
infinity to $\tau^{-1}\log R+C_1+O(R^{-2})$ and
$C_2+O(R^{-2})$, respectively, with remainders smooth in $R^{-2}$.
Consequently $\delta_L^{-1}\mathcal X D_L$ converges smoothly on
compact annuli to a map of the form
\[
 (R,\eta,\phi_0,\phi_1)\longmapsto
 \big(R^{b_1}\sqrt{\eta}\,a_0(\eta)e^{\ii\phi_0},
      R^{b_2}\sqrt{1-\eta}\,a_1(\eta)e^{\ii\phi_1}\big)
\]
with $a_0,a_1$ smooth and positive on $[0,1]$, by the residues
in \eqref{residue}. This map is a diffeomorphism onto the punctured
plane. In fact the logarithm of $|x|^{1/b_1}/|y|^{1/b_2}$ has
derivative $\tau/B(\eta)$ by \eqref{logs}, with range $\R$,
and the two square roots give nondegenerate polar parameters at
the ends. Passing to the limit in the pullback identity for
$\mathcal X D_L$ identifies the displayed cone, multiplied by
$\lambda$, with the holomorphic limit of $g_n$. In particular its
completion is analytically smooth at the vertex.

\subsection{The ordinary blowup}
For comparison we give the radial expression for the
Feldman--Ilmanen--Knopf metric~\cite{FIK}.
For $n=1$ put $s=\log(|x|^2+|y|^2)$ away from the origin and define $w>1$ by
\[
 e^s=(w-1)\left(1+(w-1)/\sqrt2\right)^{\sqrt2-1},\qquad
 w' = H(w)=\frac{(w-1)(1+(w-1)/\sqrt2)}{w}.
\]
The first right-hand side increases from zero to infinity. Choose $\Phi'(s)=w$ and set $\om_1=\ii\partial\bar\partial\Phi(s)$, $f_1=\sqrt2\,w+2-2\sqrt2$. The Hermitian eigenvalues in radial and tangential directions are $e^{-s}H$ and $e^{-s}w$. In particular,
\[
 \det(g_{i\bar j})=e^{-2s}wH,\qquad
 \nabla^{1,0} f_1=\sqrt2(x\partial_x+y\partial_y).
\]
Since $H'(w)+(1/w-\sqrt2)H(w)=2-w$, the derivative of $\log\det(g_{i\bar j})-f_1+\Phi$ with respect to $s$ is zero. This gives $\rho_{g_1}+\ii\partial\bar\partial f_1=\om_1$.

Near $e^s=0$ we have $\Phi=s+K(e^s)$ with $K$ smooth and $K'(0)=1$ by inversion. In the chart $(x,y)=(a,ab)$ a smooth potential is $\log(1+|b|^2)+K(|a|^2(1+|b|^2))$. Its complex Hessian at $a=0$ is positive in both directions. The other chart is symmetric, and $f_1$ also extends. The radial eigenvalue gives $g_1\geq H\,\dd s^2/2=\dd w^2/(2H)$. Thus $\int^\infty\dd w/\sqrt{2H(w)}=\infty$ proves completeness. At the exceptional line $w=1$ the sole nonzero tangent weight
of the gradient is the normal weight $\sqrt2$. The trace identity
gives $R_{g_1}=4-2\sqrt2$ there, so the stated constant in $f_1$
gives the second identity of \eqref{eq:sol} everywhere.

We have thus recovered the smooth case at $n=1$ and a singular
toric plane-end example for every $n>1$. Together with
Section~\ref{sec:three} this proves Theorem~\ref{th:examples}
and the remaining assertions of Corollary~\ref{cor:smooth}.

\begin{corollary}\label{cor:cover}
Neither $X_*$ nor $X_n$ for $n>1$ has a smooth orbifold covering
space.
\end{corollary}
\begin{proof}
In either example the complement of the exceptional fiber is the
punctured plane. Its inclusion in the smooth locus surjects on
fundamental groups, since a loop in the smooth locus can be moved
off the finitely many complex curves by transversality. Thus the
smooth locus is simply connected. At an isolated quotient point
the inclusion of the punctured uniformizing quotient into the
orbifold ball induces an isomorphism on orbifold fundamental
groups. Both groups identify with the local group, by simple
connectivity of the covering punctured ball. Orbifold van Kampen
now gives $\pi_1^{\rm orb}(X)=1$. Any connected orbifold cover
would be an isomorphism, whereas each surface has nontrivial
isotropy.
\end{proof}


\clearpage
\begin{thebibliography}{99}
\setlength{\itemsep}{3pt plus 1pt minus 1pt}
\bibitem{BT}
E.~Bedford and B.~A.~Taylor,
\emph{A new capacity for plurisubharmonic functions},
\href{https://doi.org/10.1007/BF02392348}{Acta Math. \textbf{149} (1982), 1--40}.

\bibitem{CC}
F.~Campana and B.~Claudon,
\emph{Abelianity conjecture for special compact K\"ahler 3-folds},
\href{https://doi.org/10.1017/S0013091513000849}{Proc. Edinb. Math. Soc. (2) \textbf{57} (2014), 55--78}.

\bibitem{CLY}
B.~Chow, P.~Lu and B.~Yang,
\emph{Lower bounds for the scalar curvatures of noncompact gradient Ricci solitons},
\href{https://doi.org/10.1016/j.crma.2011.11.004}{C. R. Math. Acad. Sci. Paris \textbf{349} (2011), 1265--1267}.

\bibitem{CCD}
C.~Cifarelli, R.~J.~Conlon and A.~Deruelle,
\emph{Properness of the Ding functional implies the existence of a shrinker on a resolution of a K\"ahler cone},
\href{https://arxiv.org/abs/2612.15696}{arXiv:2612.15696} (2026).

\bibitem{CHTX}
T.~C.~Collins, G.~Huang, F.~Tong and Y.~Xu,
\emph{Shrinking K\"ahler--Ricci solitons on toric Fano fibrations},
\href{https://arxiv.org/abs/2609.24884}{arXiv:2609.24884} (2026).

\bibitem{CD}
R.~J.~Conlon and A.~Deruelle,
\emph{Uniqueness of shrinking K\"ahler--Ricci solitons on resolutions of K\"ahler cones},
\href{https://arxiv.org/abs/2607.26054}{arXiv:2607.26054} (2026).

\bibitem{CDS}
R.~J.~Conlon, A.~Deruelle and S.~Sun,
\emph{Classification results for expanding and shrinking gradient K\"ahler--Ricci solitons},
\href{https://doi.org/10.2140/gt.2024.28.267}{Geom. Topol. \textbf{28} (2024), 267--351}.

\bibitem{CEK}
D.~Cordero-Erausquin and B.~Klartag,
\emph{Moment measures},
\href{https://doi.org/10.1016/j.jfa.2015.04.001}{J. Funct. Anal. \textbf{268} (2015), 3834--3866}.

\bibitem{Deng}
Y.~Deng,
\emph{Rigidity of positively curved steady gradient Ricci solitons on orbifolds},
\href{https://arxiv.org/abs/2504.14525}{arXiv:2504.14525} (2025).

\bibitem{EZ}
C.~Esparza and J.~Zhang,
\emph{A Matsushima theorem, uniqueness, and K-polystability for K\"ahler--Ricci shrinkers},
\href{https://arxiv.org/abs/2610.03592}{arXiv:2610.03592} (2026).

\bibitem{FIK}
M.~Feldman, T.~Ilmanen and D.~Knopf,
\emph{Rotationally symmetric shrinking and expanding gradient K\"ahler--Ricci solitons},
\href{https://doi.org/10.4310/jdg/1090511686}{J. Differential Geom. \textbf{65} (2003), 169--209}.

\bibitem{FZ}
H.~Flenner and M.~Zaidenberg,
\emph{Normal affine surfaces with $\C^*$-actions},
\href{https://doi.org/10.18910/8233}{Osaka J. Math. \textbf{40} (2003), 981--1009}.

\bibitem{Fujiki}
A.~Fujiki,
\emph{K\"ahlerian normal complex surfaces},
\href{https://doi.org/10.2748/tmj/1178229104}{Tohoku Math. J. (2) \textbf{35} (1983), 101--117}.

\bibitem{HZ}
M.~Hallgren and J.~Zhang,
\emph{Singular K\"ahler--Ricci shrinkers and polarized Fano fibrations},
\href{https://arxiv.org/abs/2605.25213}{arXiv:2605.25213} (2026).

\bibitem{IS}
N.~O.~Ilten and H.~S\"u{\ss},
\emph{K-stability for Fano manifolds with torus action of complexity 1},
\href{https://doi.org/10.1215/00127094-3714864}{Duke Math. J. \textbf{166} (2017), 177--204}.

\bibitem{Legendre}
E.~Legendre,
\emph{Toric K\"ahler--Einstein metrics and convex compact polytopes},
\href{https://doi.org/10.1007/s12220-015-9556-z}{J. Geom. Anal. \textbf{26} (2016), 399--427}.

\bibitem{LT}
E.~Legendre and C.~W.~T{\o}nnesen-Friedman,
\emph{Toric generalized K\"ahler--Ricci solitons with Hamiltonian 2-form},
\href{https://doi.org/10.1007/s00209-012-1112-y}{Math. Z. \textbf{274} (2013), 1177--1209}.

\bibitem{LW}
Y.~Li and B.~Wang,
\emph{On K\"ahler Ricci shrinker surfaces},
\href{https://doi.org/10.4310/ACTA.2026.v236.n1.a1}{Acta Math. \textbf{236} (2026), 1--50}.

\bibitem{LJZ}
Y.~Li and J.~Zhang,
\emph{Gromov--Hausdorff limits of noncollapsed K\"ahler--Ricci flows and the geometry of Ricci shrinkers},
\href{https://arxiv.org/abs/2607.25644}{arXiv:2607.25644} (2026).

\bibitem{LJZcone}
Y.~Li and J.~Zhang,
\emph{Scalar curvature bounds and tangent cones for K\"ahler--Ricci shrinkers},
\href{https://arxiv.org/abs/2610.05643}{arXiv:2610.05643} (2026).

\bibitem{LZ}
Y.~Li and W.~Zhang,
\emph{Uniqueness of K\"ahler Ricci shrinkers on toric orbifolds},
\href{https://doi.org/10.1007/s12220-025-01989-3}{J. Geom. Anal. \textbf{35} (2025), Paper No.~142}.

\bibitem{Ohsawa}
T.~Ohsawa,
\emph{Application and simplified proof of a sharp $L^2$ extension theorem},
\href{https://doi.org/10.1215/00277630-3335780}{Nagoya Math. J. \textbf{220} (2015), 81--89}.

\bibitem{Onofri}
E.~Onofri,
\emph{On the positivity of the effective action in a theory of random surfaces},
\href{https://doi.org/10.1007/BF01212171}{Comm. Math. Phys. \textbf{86} (1982), 321--326}.

\bibitem{PS}
L.~Petersen and H.~S\"u{\ss},
\emph{Torus invariant divisors},
\href{https://doi.org/10.1007/s11856-011-0039-z}{Israel J. Math. \textbf{182} (2011), 481--504}.

\bibitem{SW}
M.~Sherman and B.~Weinkove,
\emph{Interior derivative estimates for the K\"ahler--Ricci flow},
\href{https://doi.org/10.2140/pjm.2012.257.491}{Pacific J. Math. \textbf{257} (2012), 491--501}.

\bibitem{ShiZhu}
Y.~Shi and X.~Zhu,
\emph{K\"ahler--Ricci solitons on toric Fano orbifolds},
\href{https://doi.org/10.1007/s00209-011-0913-8}{Math. Z. \textbf{271} (2012), 1241--1251}.

\bibitem{SZ}
S.~Sun and J.~Zhang,
\emph{K\"ahler--Ricci shrinkers and Fano fibrations, I},
\href{https://doi.org/10.2140/courant.2027.1.25}{Courant J. Pure Appl. Math. \textbf{1} (2027), 25--39}.

\bibitem{TWWY}
V.~Tosatti, Y.~Wang, B.~Weinkove and X.~Yang,
\emph{$C^{2,\alpha}$ estimates for nonlinear elliptic equations in complex and almost complex geometry},
\href{https://doi.org/10.1007/s00526-014-0791-0}{Calc. Var. Partial Differential Equations \textbf{54} (2015), 431--453}.

\bibitem{WZ}
F.~Wang and X.~Zhu,
\emph{Singular K\"ahler--Ricci solitons and complete gradient shrinking K\"ahler--Ricci solitons on non-compact manifolds},
\href{https://arxiv.org/abs/2611.21051}{arXiv:2611.21051} (2026).
\end{thebibliography}
\end{document}